\documentclass[a4paper,12pt, reqno]{amsart} 
\usepackage{amssymb,amsthm,amsmath}
\usepackage{multirow}
\usepackage{braket}

\usepackage{enumerate}
\usepackage{ifthen}
\usepackage{graphicx} 
\usepackage{tikz-cd} 
\usepackage[colorlinks,citecolor=blue,pagebackref,hypertexnames=false]{hyperref}

 \numberwithin{equation}{section}

\usepackage{amsfonts}
\usepackage{amscd}
\usepackage{amssymb}
\usepackage{enumerate}
\usepackage{graphicx}
\allowdisplaybreaks
\usepackage{mathabx}
\usepackage{color}
\usepackage{amsbsy}
\usepackage{graphicx}
\usepackage{amsthm}
\usepackage{amsmath}
\usepackage{amsxtra}
\usepackage{mathrsfs}
\usepackage{bbm}
\usepackage{dsfont}

\usepackage{ifthen}
\usepackage{xcolor,colortbl}

\newtheorem{theorem}{Theorem}[section]
\newtheorem{lemma}[theorem]{Lemma}
\newtheorem{corollary}[theorem]{Corollary}
\newtheorem{proposition}[theorem]{Proposition}

\theoremstyle{definition}
\newtheorem{definition}[theorem]{Definition}
\newtheorem{remark} [theorem]{Remark}
\newtheorem{example}[theorem]{Example}

\theoremstyle{remark}

\numberwithin{equation}{section}

\numberwithin{equation}{section}
\definecolor{red}{rgb}{1.0, 0.0, 0.0}
\newcommand{\Bea}{\begin{eqnarray*}}
	\newcommand{\Eea}{\end{eqnarray*}}
\newcommand{\Be} {\begin{equation*}}
	\newcommand{\Ee} {\end{equation*}}
\newcommand{\be} {\begin{equation}}
	\newcommand{\ee} {\end{equation}}
\newcommand{\bea} {\begin{eqnarray}}
	\newcommand{\eea} {\end{eqnarray}}

\newcommand{\M}{\mathbb{M}}

	{\qed\bigskip}

	\newcounter{alphabet}

	\ifx\undefined\bysame
	\newcommand{\bysame}{\leavevmode\hbox to3em{\hrulefill}\,}
	\fi
	\usetikzlibrary{patterns}

	\title[Asymptotic behavior on metric measure spaces]
	{Asymptotic behavior of solutions to the  fractional heat equation
		on metric measure spaces}

	\author{Masahiro Ikeda}
	\address{
		Masahiro Ikeda \endgraf
		Graduate School of Information Science and Technology \endgraf
		The University of Osaka \endgraf
		1-5, Yamadaoka, Suita-shi, Osaka
		565-0871, Japan/\endgraf
		Center for Advanced Intelligence Project \endgraf
		RIKEN, Japan
	}
	\email{ikeda@ist.osaka-u.ac.jp/masahiro.ikeda@a.riken.jp}

	\author{Shyam Swarup Mondal} \address{Shyam Swarup Mondal    \endgraf Stat-Math Unit\endgraf Indian Statistical Institute  Kolkata \endgraf BT Road,  Baranagar, Kolkata  700108, India } \email{mondalshyam055@gmail.com}

	\author{Iswarya Sitiraju} \address{Iswarya Sitiraju  \endgraf Department of Mathematics \endgraf Indian Institute of Technology Bombay \endgraf  Powai, Mumbai, Maharashtra 40007,6 India } \email{iswaryasitiraju1@gmail.com}


\begin{document}

	
 		\allowdisplaybreaks
		\begin{abstract}
			Let $(\M,d,\mu)$ be a metric measure space with global volume growth $\mu(B(x,r))\simeq r^{\beta}, \beta>0$, and let $\mathcal{L}$ be a nonnegative self-adjoint operator on $L^{2}(\M,\mu)$. In this paper, we study the semilinear fractional
			equation $\partial_t u+\mathcal{L}^{\alpha}u=\lambda|u|^{p-1}u$ on $\M$, with $\lambda\in\{-1,1\}$ and $0<\alpha\le 1$. Under suitable heat kernel assumptions, we establish local well-posedness for $L^q$ initial data in the subcritical range $1<p<1+\frac{2\alpha q}{\beta}$ and global existence under
a suitable smallness condition in a supercritical range.  
For \(\lambda=-1\) and any \(p>1\), we establish the existence and uniqueness of a global nonnegative mild solution for arbitrary nonnegative \(L^1\) initial data.  
We further investigate the large-time behavior of these solutions and show that, in the supercritical range $p>1+\frac{2\alpha}{\beta}$, the asymptotic profile is given by a positive multiple of the fractional heat kernel,
whereas the total mass tends to zero in the critical and subcritical ranges $1<p\leq1+\frac{2\alpha}{\beta}$. Our framework encompasses several important settings, including Euclidean diffusion, conservative uniformly elliptic operators, sub-Laplacians on Carnot groups, and suitable complete Riemannian manifolds.

		\end{abstract}
		
		\maketitle
		\section{Introduction}
		 The interplay between diffusion and nonlinear absorption plays a fundamental role in determining the qualitative and asymptotic behavior of solutions to a wide class of evolution equations arising in physical and biological models. A central problem is to understand,  which effect wins as time goes on and in this direction.  In this paper, we investigate this problem in the general framework of metric measure spaces, encompassing Euclidean spaces, Carnot groups, and a broad class of Riemannian manifolds. More precisely, let $(\M,d,\mu)$ be a metric measure space with global volume growth $\mu(B(x,r))\simeq r^{\beta}$, and let $\mathcal{L}$ be a nonnegative
		 self-adjoint operator on $L^{2}(\M,\mu)$. 		 The main aim of this paper is to study the well-posedness of the semilinear fractional equation 
		\begin{equation}\label{eq:main}
			\begin{cases}
				\partial_t u+\mathcal{L}^{\alpha}u=\lambda |u|^{p-1}u, & (t,x)\in(0,\infty)\times \M,\\[2pt]
				u(0)=u_0, & u_0\in L^{q}(\M), q\geq 1
			\end{cases}
		\end{equation}
		with $\lambda\in\{-1,1\}$ and the large-time behavior of its nonnegative solutions in the absorption case
		$\lambda=-1$ 
		\begin{equation}\label{eq:main1}
			\begin{cases}
				\partial_t u + \mathcal{L}^{\alpha} u = -u^{p}, & (t,x)\in(0,\infty)\times \M,\\
				u(0)=u_0\ge 0, & u_0\in L^{1}(\M),
			\end{cases}
		\end{equation}
		where  $p>1$ and $ 0<\alpha\le 1.$  Our primary objective is to understand the interplay between the fractional diffusion operator \(\mathcal L^\alpha\) and the absorption nonlinearity \(|u|^{p-1}u\), and to identify how this interaction determines the asymptotic behavior of solutions in different ranges of the exponent \(p\). By {large-time behavior} we mean the description of the solution $u(t)$ as $t\to\infty$: whether the total mass $\int_M u(t)\,d\mu$ survives or   tends to zero,  and at what rate $u(t)$ decays in $L^{q}$. The study of the long-time dynamics of solutions to nonlinear evolution equations is a fundamental problem in the theory of partial differential equations.  Large-time analysis only makes sense if the solution is {global}, that is, defined for every $t>0$.    
		
		For the source case $\lambda=+1$, equation \eqref{eq:main} is of Fujita type and the local theory in $L^{q}$ goes back to Weissler  \cite{Weis}.  For the classical  Laplacian on $\mathbb{R}^{n}$, Fujita  \cite{Fujita}   showed that for $1<p<1+\frac{2}{n}$ no nontrivial nonnegative datum produces a
		global solution, whereas for $p>1+\frac{2}{n}$ global solutions exist for small   data. In the critical case $p=1+\frac{2}{n}$, every nontrivial nonnegative  solution also blows up  \cite{Hayakawa,KobayashiSiraoTanaka,Weissler81}.  
		For the fractional Laplacian, we refer to \cite{Sugitani,GueddaKirane}.   Subsequently, Ikeda and Taniguchi \cite{IT} investigated global well-posedness and blow-up phenomena for semilinear heat equations associated with nonnegative self-adjoint operators.  On   nilpotent and stratified groups, including the Heisenberg group, a similar analysis holds with the homogeneous dimension $Q$; see    \cite{Zhang, Pascucci}. On    Riemannian manifolds, the Fujita exponent depends on the geometry through  the growth of geodesic balls  \cite{ZhangEJDE}. For general unimodular Lie groups with  polynomial volume growth, including Carnot groups, see \cite{RuzhanskyYessirkegenov}. For metric measure spaces with Gaussian  heat kernel bounds and polynomial volume growth, blow-up at the critical  exponent was obtained in  \cite{MegliolPunzo}.
		
		In the absorption case $\lambda=-1$ the nonlinearity has a favorable sign, so the blow-up of the source case does not occur and solutions are global for every $p>1$. For $L^1$ initial data, the situation is more delicate,
		since the nonlinearity $F(u)=|u|^{p-1}u$ does not, in
		general, map $L^1(\M)$ into itself. Brezis and Friedman  \cite{BrezisFriedman} studied the problem with measures as initial data and showed that the critical value $p=1+\frac{2}{n}$ is also the threshold  for the existence of a solution with a Dirac mass as initial datum.  For nonnegative integrable data, global solutions for every $p>1$ with the mass identity are established in the Euclidean case in \cite{BK}, and for the
		fractional Laplacian in \cite{FK}. On the Heisenberg group, Fino \cite{Fino} proved global existence and uniqueness for every $p>1$.  We refer to  \cite{KiraneFinoAyoub} for global solutions for the mixed local-nonlocal operator.

		The large-time behavior of solutions to linear and nonlinear heat equations has   received considerable attention over the past few decades.  In the linear setting, the asymptotic behavior is closely related to the large-time properties of the heat semigroup and its heat kernel. In particular,    Grigor'yan, Papageorgiou, and Zhang \cite{GPZ} investigated the asymptotic behavior of heat semigroups on certain Riemannian manifolds, while Anker, Papageorgiou, and Zhang \cite{APZ} studied the asymptotic behavior of solutions to the heat equation on noncompact symmetric spaces.  Also for fractional heat semigroups on metric measure spaces, we refer to \cite{HJ}.   For the  nonlinear equation with absorption   the pioneering work of Ben-Artzi and Koch  \cite{BK} on $\mathbb{R}^{n}$ showed that the mass of solutions to $u_t-\Delta u+u^{p}=0$ decays to zero if and only if $1<p\le 1+2/n$, while for $p>1+2/n$ the solution is asymptotic to a multiple of the heat kernel with a strictly positive limiting
		mass. This was extended to the fractional Laplacian by Fino and Karch  \cite{FK}, with critical exponent $1+2\alpha/n$, and to the Heisenberg group by Fino  \cite{Fino}. More recently, the Dunkl Laplacian has been treated by Mukherjee \cite{Mukherjee}.  We also refer to  \cite{GmiraVeron, KaminPeletier, EscobedoKavian, EscobedoKavianMatano} for large-time behavior in the Euclidean case.

		\subsection{Main Results}  The mass decay and asymptotic profiles has been investigated by several authors in the literature for either only nonlinear equations in Euclidean spaces or other specific geometric settings, and the existing results are tied to specific settings and often use tools such as the Fourier transform, scaling, or explicit kernels.  The main aim of this work is to remove this dependence, i.e., we use the spectral decomposition of $\mathcal{L}$ instead of the Fourier transform, and unify studies of the large-time behavior of semilinear fractional heat equations on a general class of metric measure spaces.

		Let $(\mathbb M,d, \mu)$ be a metric space endowed with a nonnegative Borel measure $\mu$  that satisfies the  volume density 
		$$
		\mu(B(x, r)) \simeq r^\beta
		$$
		for all $x \in \mathbb{M}$, $r>0$, and $\beta>0.$  Let $\mathcal{L}$ be a nonnegative self-adjoint operator on $L^{2}(\M,\mu)$ and  let  $p_t(\cdot, \cdot)$ be the heat kernel for  the heat semigroup associated with $\mathcal{L}$, i.e.,
		$$
		e^{-t\mathcal L}f(x)=\int_{\mathbb{M}} p_t(x, y) f(y) d \mu(y).
		$$
		For $t>0$ and   for all $x, y, x' \in \mathbb{M}$, we shall make the following assumptions on the  heat kernel $p_t$: 
		\begin{itemize}
			\item[(A1)] The Gaussian upper bound:
			\begin{equation*}
				0< p_t(x,y)\leq
				\frac{C}{\mu(B(x,\sqrt t))}
				\exp\left(-c\,\frac{d(x,y)^2}{t}\right).
			\end{equation*}
			
			\item[(A2)] The kernel is differentiable in time for
			$t>0$, with Gaussian derivative bound
			\begin{equation*} 
				|\partial_t p_t(x,y)|\leq
				\frac{C}{t\,\mu(B(x,\sqrt t))}
				\exp\left(-c\,\frac{d(x,y)^2}{t}\right).
			\end{equation*}
			
			\item[(A3)] For some $\varepsilon\in(0,1]$, local spatial regularity:
			\begin{equation*} 
				\begin{split}
					|p_t(x,y)-p_t(x',y)|
					&\leq\frac{C}{\mu(B(x,\sqrt t))}
					\left(\frac{d(x,x')}{\sqrt t}\right)^\varepsilon
					\exp\left(-c\,\frac{d(x,y)^2}{t}\right), \quad d(x,x')\le\sqrt t.
				\end{split}
			\end{equation*}
			
		\end{itemize}
		For $0<\alpha\leq 1$, let $K_{\alpha,t}^{\mathcal L}$
denote the integral kernel of the semigroup
$e^{-t\mathcal L^\alpha}$.
        We further assume that the semigroup
		is conservative, that is,
		\begin{equation}\label{pre:sub-conservative1}
			\int_{\mathbb M} K_{\alpha,t}^{\mathcal L}(x,y)\,d\mu(y)=1,
		\end{equation}
		for every $t>0$ and almost every $x\in\mathbb M$. 	Then under the above assumptions, the main results of this manuscript are as follows.
		
		In this general setting we study well-posedness for $\lambda=\pm1$ and the large-time behavior  for the system \eqref{eq:main}.  Our first main results   concerning the well-posedness of \eqref{eq:main} with $L^q, q\geq 1$ initial data.  More precisely,   for $1\le q<\infty$ and $\lambda\in\{-1,1\}$,  we prove  
		\begin{itemize}
			\item   \textbf{Local well-posedness:}  local existence of a unique mild solution in the subcritical  region $1<p<1+\tfrac{2\alpha q}{\beta}$ in Theorem \ref{thm:wp-local};
			\item \textbf{Global well-posedness:}   existence of a global mild solution for small data in the supercritical range $p>1+\tfrac{2\alpha q}{\beta}$ in Theorem \ref{thm:wp-global}.

		\end{itemize}

		However, investigating its asymptotic behavior requires the existence of a global solution, which depends strongly on the nature of the nonlinearity and in the absorption case
		$\lambda=-1$ of \eqref{eq:main1}. For every $p>1$ and every $0\le u_0\in L^{1}(\M)$, in Theorem \ref{thm:wp-absorption} we prove existence of a 
		global nonnegative mild solution  to \eqref{eq:main1}  that satisfies  the mass identity
		$$  M(t)=\int_M u(t)\,d\mu =\int_M u_0\,d\mu-\int_0^t\!\!\int_M u^{p}\,d\mu\,ds.$$ 
		Consequently, \(M(t)\) is nonnegative and non-increasing, and hence admits a finite limit as \(t\to\infty\).

		\begin{remark}
			The  above global existence holds for arbitrary nonnegative \(L^1\)-initial data and for every \(p>1\), including both the critical and supercritical ranges. In contrast to the source equation, where the nonlinear term may lead to finite-time blow-up, the absorption term provides a dissipative mechanism that prevents such blow-up. The proof relies on the positivity, contractivity of the fractional heat semigroup,  and the comparison principle.
		\end{remark}
		In our next main results, we consider $0 \leqslant u_0 \in L^1(\mathbb{M}), u_0 \not \equiv 0$, and let $u \in C\left([0, \infty) ; L^1(\mathbb{M})\right)$ be a global nonnegative mild solution of \eqref{key} with $\lambda=-1$. 
		\begin{itemize}
			\item    Then 
			in the supercritical case $p>1+\frac {2\alpha}\beta  $,  for $0<\alpha\leq 1$,
			\begin{itemize}
				\item  $\lim _{t \rightarrow \infty} M(t)  \to M_{\infty}>0$,
				\item For every fixed base point $x_0 \in \mathbb{M}$ and every $q \in[1, \infty]$,
				$$
				t^{\frac{\beta}{2 \alpha}\left(1-\frac{1}{q}\right)}\left\|u(t)-M_{\infty} K_{\alpha, t}^{\mathcal{L}}\left(\cdot, x_0\right)\right\|_{L^q} \longrightarrow 0 \quad \text { as } t \rightarrow \infty,
				$$
				where $K_{\alpha, t}^{\mathcal{L}}$ is the kernel of $e^{-t \mathcal{L}^\alpha}$.
			\end{itemize}
			
			\item In the subcritical and critical cases
			$1<p\leq1+\frac{2\alpha}{\beta}$, for
			$0<\alpha\leq1$, we have $M(t)\to0$ as
			$t\to\infty$.
		\end{itemize}

		The exponent $p=1+\frac{2\alpha}{\beta}$ separates
		the regime in which the absorption eliminates all
		the mass from the regime in which a positive amount
		of mass survives. The critical case belongs to the
		mass-decay regime. In the supercritical case
		$p>1+\frac{2\alpha}{\beta}$, we show that the
		absorption effect is sufficiently weak at large
		times so that the solution asymptotically behaves
		like a linear fractional heat flow with a positive
		limiting mass. On the other hand, in the subcritical
		and critical cases, we establish the decay of the
		total mass to zero for the entire range
		$0<\alpha\leq1$. The proofs combine semigroup
		estimates, comparison arguments, and heat-kernel
		asymptotics. In particular, the analysis of the
		subcritical and critical cases relies on a uniform
		tail estimate for the fractional heat kernel,
		the mass identity, and the polynomial volume growth
		of the underlying space.
		
		Our framework covers a broad range of classical settings studied extensively in the literature, as well as several novel cases.  For example, it applies to the   following pairs $(\M,\mathcal{L})$, where $\beta$ is the volume-growth exponent and   $p_c=1+\frac{2\alpha}{\beta}$ is the critical exponent in each case.
		\begin{itemize}
			\item  {Euclidean Laplacian:} $\M=\mathbb{R}^{n}$ with Lebesgue measure and
			$\mathcal{L}=-\Delta$; here $\beta=n$.
			\item  {Neumann Laplacian on a half-space:}
			$\M=\mathbb{R}^{n}_{+}=\{x\in\mathbb{R}^{n}:x_n>0\}$ and $\mathcal{L}=-\Delta_N$;
			here $\beta=n$.
			\item  {Sub-Laplacian on the Heisenberg group:}
			$\M=\mathbb{H}^{m}=\mathbb{R}^{2m+1}$ with Haar measure and
			$\mathcal{L}=-\Delta_{\mathbb{H}}=-\sum_{j=1}^{m}(X_j^{2}+Y_j^{2})$; here
			$\beta=Q=2m+2$.
			\item  {Sub-Laplacian on the Engel group:} $\M=\mathbb{R}^{4}$ with Haar
			measure and $\mathcal{L}=-(X_1^{2}+X_2^{2})$; here $\beta=Q=7$, although the
			topological dimension is $4$.
			\item  {Riemannian manifolds:} $\M$ a complete connected $n$-dimensional
			manifold with nonnegative Ricci curvature and positive asymptotic volume ratio,
			with $\mathcal{L}=-\Delta_g$ the Laplace--Beltrami operator; here $\beta=n$. A
			concrete example is $\mathbb{R}^{2}$ with the metric $g=dr^{2}+f(r)^{2}d\theta^{2}$,
			$f(r)=\frac{r+\tanh r}{2}$, for which $\beta=2$.
			\item  {Divergence-form operators with bounded weights:}
			$\M=\mathbb{R}^{n}$ with $d\mu=w(x)\,dx$, $0<m_0\le w\le m_1<\infty$, and
			$\mathcal{L}=-w^{-1}\operatorname{div}(A\nabla)$ with $A$ symmetric and uniformly
			elliptic relative to $w$; here $\beta=n$.
			\item  {Unbounded fractals:} a Laakso-type space $(\M_Q,d_Q,\mu_Q)$ with
			the nonnegative generator $\mathcal{L}=\mathcal{L}_Q$ of a strongly local
			Dirichlet form; here $\beta=Q$.
		\end{itemize}
		In the case of the Dunkl Laplacian, $\M=\mathbb{R}^{n}$ with the measure $\mu_k$   and $\mathcal{L}=-\Delta_k$, where $Q=n+2\sum_{a\in \mathcal{R}_+}k(a)$, the Gaussian bound  fails in general. For  a detailed study, we refer to Section \ref{sec7}.

		\subsection{Novelty of the paper}
		More
		precisely, the novelty lies in the following points:
		\begin{itemize}
			\item \textbf{Generality of the framework:} In our framework, the results are formulated
			in terms of the volume growth exponent $\beta$ and
			suitable heat kernel assumptions, allowing us to
			cover a wide variety of geometric settings.
			In particular, the critical exponent
			$1+\frac{2\alpha}{\beta}$ reflects the geometry
			of the underlying space rather than merely its
			topological dimension. For instance, $\beta=Q=2m+2$
			on the Heisenberg group $\mathbb H^m$, whereas
			$\beta=7$ on the Engel group, whose topological
			dimension is $4$.	To illustrate the generality of our framework,
			we present several examples in Section \ref{sec7},
			including Euclidean spaces, the Neumann Laplacian
			on a half-space, the Heisenberg and Engel groups,
			complete Riemannian manifolds, and unbounded
			fractals with Gaussian heat kernel bounds.
			Moreover, fractional powers of the underlying
			operator are treated through subordination
			rather than Fourier analysis.

			\item \textbf{Global well-posedness:}  In Theorem \ref{thm:wp-absorption}, we establish
			the global well-posedness of \eqref{eq:main1} in the
			absorption case $\lambda=-1$ for every $p>1$,
			without imposing any smallness assumption on the
			nonnegative initial data. This is particularly
			important in the critical and supercritical
			regimes, where the standard fixed-point approach
			alone does not directly yield global solutions
			for arbitrary initial data.
			
			\item \textbf{Mass-decay argument:} In the Euclidean setting and in more structured
			geometric settings, such as the Heisenberg group,
			the test-function method is a standard approach to
			studying the behavior of solutions in the subcritical
			and critical regimes. However, in our general metric
			measure space framework, where cut-off functions are
			naturally constructed as Lipschitz functions of the
			distance, a direct implementation of this method
			based on a L\'evy-type representation of
			$\mathcal L^\alpha$ and a C\'ordoba--C\'ordoba-type
			inequality requires the absolute convergence of the
			corresponding L\'evy integral, which is guaranteed
			by the available estimates for $0<\alpha<\frac12$.

			To overcome this restriction, we employ an alternative
			approach based on a uniform tail estimate for the
			fractional heat kernel, which, combined with the
			comparison principle and the mass identity, leads
			to a contradiction whenever the limiting mass is
			strictly positive. This enables us to establish in
			Theorem \ref{thm:mass-decay} that $M(t)\to0$ as
			$t\to\infty$ for $1<p\leq1+\frac{2\alpha}{\beta}$
			throughout the entire range $0<\alpha\leq1$.
			Our argument treats the subcritical and critical
			cases simultaneously and requires neither explicit
			heat kernel formulas nor time-derivative estimates
			or spatial H\"older regularity of the heat kernel.
			In particular, the proof relies only on polynomial
			volume growth, Gaussian upper bounds, and the
			positivity and conservativity of the heat semigroup.

		\end{itemize}

		The paper is organized as follows. In Section \ref{sec2} we recall the geometric setting and the heat kernel assumptions, and collect the properties of the fractional semigroup, including the subordination formula and kernel estimates. Section \ref{sec3} is devoted to the comparison principle on metric measure spaces.  In Section \ref{sec4} we discuss well-posedness of the  system \eqref{eq:main}   for $L^{q}$ initial data, and prove global nonnegative solutions for $\lambda=-1$ and every $p>1$.  We study the large-time behavior in the supercritical case and subcritical case in Section \ref{sec5}  and Section \ref{sec6}, respectively. Finally, in Section \ref{sec7} we present examples to which our results apply.

		\section{Preliminaries}\label{sec2}
		In this section we recall  geometric assumptions on  $(\mathbb M,\mu)$ and properties of the Heat semigroup on $\mathbb M$. Our notation and conventions mostly follow \cite{HJ} and \cite{AG}. For a thorough
		treatment of analysis on metric measure spaces, we refer the reader to \cite{AG, FOT, MegliolPunzo, IT, BrezisFriedman}.

		Let $(\mathbb M,d, \mu)$ be a metric space endowed with a nonnegative Borel measure $\mu$  that satisfies the  volume density 
		$$
		\mu(B(x, r)) \simeq r^\beta
		$$
		for all $x \in \mathbb{M}$, $r>0$, and $\beta>0,$ where   $B(x, r)$ is the ball in $\mathbb{M}$ with radius $r$ centered at the point $x \in \mathbb{M}$, i.e.,
		$$
		B(x, r):=\{y \in \mathbb{M}: d(x, y)<r\} .
		$$

		A family $\left\{p_t\right\}_{t>0}$ of measurable functions on $\mathbb{M} \times \mathbb{M}$ is called a heat kernel if for almost all $x, y \in \mathbb{M}$ and $s, t>0$, it satisfies
		\begin{enumerate}
			\item   \emph{Positivity}:  $ p_t(x, y) \geq 0$;
			
			\item  \emph{Total mass inequality}:  $$\displaystyle \int_{\mathbb{M}} p_t(x, y) d \mu(y) \leq 1;$$
			\item   \emph{Symmetry and semigroup property}: 
			$$ p_t(x, y)=p_t(y, x), \quad  p_{s+t}(x, y)=\displaystyle\int_{\mathbb{M}} p_s(x, z) p_t(z, y) d \mu(z);$$
			  
  \item \emph{Approximation of identity}: 
\[
\lim_{t\to0^+}\|P_tf-f\|_{L^2(\M)}=0,
\qquad f\in L^2(\M).
\]
			
		\end{enumerate}
		\emph{Stochastically complete/conservative:} The space $\mathbb{M}$ is called stochastically complete if for all  $x\in \mathbb{M}$ and $t>0$,   we have $$ \int_{\mathbb{M}} p_t(x, y) d \mu(y)=1.$$ 
		Any heat kernel satisfying  conditions (1)-(4) gives rise to the heat semigroup $\left\{P_t\right\}_{t>0}$, where $P_t$ is  defined on $L^2(\mathbb{M}, \mu)$ by
		$$
		P_t f(x)=\int_{\mathbb{M}} p_t(x, y) f(y) d \mu(y).
		$$ 
		The infinitesimal  generator $\mathcal{L}$ of the semigroup $\left\{P_t\right\}_{t>0}$ is defined by 
		$$\mathcal{L}f=\lim_{t\to 0}\frac{f-P_tf}{t},$$
		where the limit is taken in the sense of $L^2(\M, \mu).$ Using the symmetry and contractivity, the generator  $\mathcal L$ is a nonnegative self-adjoint operator  and the semigroup $P_t$ can be  recovered from $\mathcal L$ as  $$P_t=e^{-t\mathcal L},$$
		where the right hand side is understood in the sense of spectral theory.  Moreover, in the case of conservative, for $1\leq r\leq\infty$, the following  holds
		$$
		\|P_tf\|_r\leq\|f\|_r \quad \text{and}\quad 
		\int_{\mathbb M}P_tf\,d\mu=\int_{\mathbb M}f\,d\mu.$$

		Throughout the asymptotic analysis, we work with a
		version of the heat kernel for which the symmetry
		and semigroup properties hold pointwise for all
		$x,y\in\M$ and $s,t>0$. Whenever conservativity is
		assumed, the conservation identity is understood
		to hold for every $x\in\M$ and $t>0$.
		\subsection{Heat-kernel assumptions}
		For all $t>0$ and   for all $x, y, x' \in \mathbb{M}$, we assume the following  conditions on the heat kernel $p_t$:  
		\begin{itemize}
			\item[(A1)] The Gaussian upper bound:
			\begin{equation}\label{pre:A1}
				0< p_t(x,y)\leq
				\frac{C}{\mu(B(x,\sqrt t))}
				\exp\left(-c\,\frac{d(x,y)^2}{t}\right).
			\end{equation}
			
			\item[(A2)] The kernel is differentiable in time for
			$t>0$, with Gaussian derivative bound
			\begin{equation}\label{pre:A2}
				|\partial_t p_t(x,y)|\leq
				\frac{C}{t\,\mu(B(x,\sqrt t))}
				\exp\left(-c\,\frac{d(x,y)^2}{t}\right).
			\end{equation}
			
			\item[(A3)] For some $\varepsilon\in(0,1]$, local spatial regularity:
			\begin{equation}\label{pre:A3}
				\begin{split}
					|p_t(x,y)-p_t(x',y)|
					&\leq\frac{C}{\mu(B(x,\sqrt t))}
					\left(\frac{d(x,x')}{\sqrt t}\right)^\varepsilon
					\exp\left(-c\,\frac{d(x,y)^2}{t}\right), \quad d(x,x')\le\sqrt t.
				\end{split}
			\end{equation}
			
		\end{itemize}
		In addition, if we consider the following  assumption to the above:
		\begin{itemize}
			\item[(A4)] The two-sided Gaussian bounds:
			\begin{equation}\label{pre:A4}
				c_1\frac{e^{-c_2 d(x,y)^2/t}}{\mu(B(x,\sqrt t))} 
				\leq p_t(x,y)\leq
				c_3\frac{e^{-c_4 d(x,y)^2/t}}{\mu(B(x,\sqrt t))},
			\end{equation}
		\end{itemize}
		we can also get a lower bound for the kernel estimate, see \eqref{pre:kernel-lower}. Under the volume density assumption,  the normalizing factor
		$\mu(B(x,\sqrt t))^{-1}$ is comparable to $t^{-\frac{\beta}{2}}$ which will be used   for the kernel calculations. From the (A2) assumption, we have the following $L^1$ norm estimate of the derivative of the heat kernel. 
		\begin{lemma}\label{Lemma}
			For a fixed $x_0\in \mathbb{M}$,  $
			\left\|\partial_s p_s\left(\cdot, x_0\right)\right\|_{L^1}  \leqslant \frac{C}{s},
			$ where the constant $C$ is independent of $x_0$. 
		\end{lemma}
		\begin{proof}
			Set $r=\sqrt{s}$, $A_0=B(x_0,r)$, and
			$A_k=B(x_0,2^kr)\setminus B(x_0,2^{k-1}r)$ for $k\geq1$.
			For $x\in A_k$, the inclusion
			$B(x_0,2^kr)\subset B(x,2^{k+1}r)$ and doubling condition give
			\[
			\frac{1}{\mu(B(x,r))}
			\leq \frac{C_D^{k+1}}{\mu(B(x_0,2^kr))},
			\]
			where  \(C_D\) is the doubling constant. Now  using  the fact that $\mu(A_k)\leq\mu(B(x_0,2^kr))$,  assumption (A2) yields
			\begin{align*}
				\|\partial_s p_s(\cdot,x_0)\|_{L^1}
				&\leq \frac{C}{s}\int_{\mathbb M}
				\frac{e^{-c d(x,x_0)^2/s}}{\mu(B(x,\sqrt{s}))}\,d\mu(x)\\
				&\leq \frac{C}{s}
				\left(C_D+\sum_{k=1}^{\infty}
				C_D^{k+1}e^{-c4^{k-1}}\right)
				\leq \frac{C}{s},
			\end{align*}
			since the exponential decay makes the series convergent.
		\end{proof}

		Let $\{E_\lambda\}_{\lambda\geq0}$ be the spectral resolution of
		$\mathcal L$. Then for $0<\alpha\leq1$, using spectral theory, we define
		\[
		\mathcal L^\alpha f=\int_{[0,\infty)}\lambda^\alpha\,dE_\lambda f,
		\qquad
		D(\mathcal L^\alpha)
		=\left\{f\in L^2:
		\int_{[0,\infty)}\lambda^{2\alpha}\,
		d\langle E_\lambda f,f\rangle<\infty\right\}.
		\]
		We write   $S_\alpha$ as  the heat semigroup $S_\alpha(t)=e^{-t\mathcal L^\alpha}$. For $0<\alpha<1$, the   subordination density (see \cite{AG}) $\eta_t^\alpha(s)$ is non negative and characterized by
		\begin{equation}\label{pre:laplace}
			\int_0^\infty e^{-\lambda s}\eta_t^\alpha(s)\,ds
			=e^{-t\lambda^\alpha},\quad \lambda\geq0.
		\end{equation}
		In particular,
		\begin{equation}\label{pre:eta-mass}
			\int_0^\infty\eta_t^\alpha(s)\,ds=1.
		\end{equation}
		From  \cite{SSV,HJ},   the density $\eta_t^\alpha$ satisfies following  standard estimates      
		\begin{align*}
			\eta_t^\alpha(s)
			&=t^{-1/\alpha}\eta_1^\alpha(s t^{-1/\alpha}),\\
			\eta_t^\alpha(s)&\leq C_\alpha t s^{-1-\alpha},\\
			\eta_t^\alpha(s)&\geq c_\alpha t s^{-1-\alpha},
			\qquad s\geq t^{1/\alpha}.   
		\end{align*}
		Moreover, $\eta_1^\alpha$ is continuous and bounded on $(0,\infty)$. Consequently, combining boundedness with the above upper estimate, we obtain
		\[
		\eta_1^\alpha(s)\lesssim
		\min\{1,s^{-1-\alpha}\}
		\lesssim (1+s)^{-1-\alpha},
		\qquad s>0.
		\]
		For  $0<\alpha\leq1$,  let $K_{\alpha, t}^{\mathcal{L}}(\cdot, \cdot)$ be the integral kernel of the semigroup $e^{-t \mathcal{L}^\alpha}$. From the  subordinative formula \cite{AG}, $K_{\alpha, t}^{\mathcal{L}}(\cdot, \cdot)$ can be expressed as
		$$
		K_{\alpha, t}^{\mathcal{L}}(x, y)=\int_0^{\infty} \eta_t^\alpha(s) p_s(x, y) d s,
		$$
		where $p_s(\cdot, \cdot)$ be the integral kernel of the heat semigroup $\left\{e^{-s \mathcal{L}}\right\}_{s>0}$. 
		For $\alpha=1$,  the subordination density $\eta_t^\alpha$ becomes the Dirac delta measure at \(t\), consequently  it becomes $K_{1,t}^{\mathcal L}=p_t$.

		For $0<\alpha\leq1$, $S_\alpha(t)$ preserves positivity, is
		contractive on every $L^r$, $1\leq r\leq\infty$, and is strongly
		continuous when $r<\infty$. Its kernel is symmetric and conservative, i.e., 
		\begin{equation}\label{pre:sub-conservative}
			\int_{\mathbb M}K_{\alpha,t}^{\mathcal L}(x,y)\,d\mu(y)=1
		\end{equation}
		and consequently,
		\[
		\int_{\mathbb M}S_\alpha(t)f\,d\mu=\int_{\mathbb M}f\,d\mu,
		\qquad f\in L^1.
		\]

		From \cite{HJ} we  recall the  following estimates for the heat kernel of the semigroup $e^{-t \mathcal{L}^\alpha}$. 
		\begin{proposition}\label{pre:kernel-estimates}
			Let $0<\alpha<1$,  if (A1) holds, then   
			\begin{equation}\label{pre:kernel-upper}
				0\leq K_{\alpha,t}^{\mathcal L}(x,y)
				\leq \frac{C_\alpha t}
				{(t^{1/(2\alpha)}+d(x,y))^{\beta+2\alpha}}.
			\end{equation}
			If (A4) also holds, then
			\begin{equation}\label{pre:kernel-lower}
				K_{\alpha,t}^{\mathcal L}(x,y)
				\geq \frac{c_\alpha t}
				{(t^{1/(2\alpha)}+d(x,y))^{\beta+2\alpha}}.
			\end{equation}
			If (A2) holds, then
			\begin{equation}\label{pre:kernel-time}
				|\partial_tK_{\alpha,t}^{\mathcal L}(x,y)|
				\leq \frac{C_\alpha}
				{(t^{1/(2\alpha)}+d(x,y))^{\beta+2\alpha}}.
			\end{equation}
		\end{proposition}

		For $p>1$, we set $F(z)=|z|^{p-1}z$ for $z\in\mathbb R$.
		Throughout the paper, whenever we restrict our attention
		to nonnegative solutions, we simply write $u^p$ in place
		of $F(u)$, since $F(u)=u^p$ for $u\geq 0$. For $\lambda\in\{-1,1\},$ consider the following  nonlinear Cauchy problem
		\begin{equation}\label{Heat equation}
			\begin{cases}
				\partial_tu+\mathcal L^\alpha u=\lambda F(u),
				&(t,x)\in(0,T)\times\mathbb M,\\
				u(0)=u_0\in L^q(\mathbb M),& \quad1\leq q<\infty. 
			\end{cases}
		\end{equation}

		\begin{definition}
			A mild solution of \eqref{Heat equation} on $[0,T]$ is a function
			$u\in C([0,T];L^q)$ such that $F(u)\in L^1((0,T);L^q)$ and for all $0\leq t\leq T$ 
			\begin{equation}\label{pre:mild}
				u(t)=S_\alpha(t)u_0+
				\lambda\int_0^tS_\alpha(t-s)F(u(s))\,ds,
				\qquad  S_\alpha(t)=e^{-t\mathcal L^\alpha}.
			\end{equation}
		\end{definition}  On an infinite interval these requirements are imposed on each finite time interval.  For a nonnegative absorption solution (i.e.,  solution corresponding to $\lambda=-1$) with $q=1$,  equation \eqref{pre:mild}
		and positivity gives
		\[
		0\leq u(t)\leq S_\alpha(t)u_0.
		\]
		Using \eqref{pre:sub-conservative},  in the case of  absorbing nonlinearity, i.e., $\lambda=-1$, the mass can be calculated as    
		\begin{align*}
			\int_{\mathbb M}u_0\,d\mu
			&=\int_{\mathbb M}S_\alpha(t)u_0\,d\mu\\
			&=\int_{\mathbb M}u(t)\,d\mu
			+\int_0^t\int_{\mathbb M}
			S_\alpha(t-s)u(s)^p\,d\mu\,ds\\
			&=\int_{\mathbb M}u(t)\,d\mu
			+\int_0^t\int_{\mathbb M}u(s)^p\,d\mu\,ds.
		\end{align*}
		Therefore
		$$
		\int_{\mathbb M}u(t)\,d\mu=
		\int_{\mathbb M}u_0\,d\mu-\int_0^t\int_{\mathbb M}u(s)^p\,d\mu\,ds.$$
		
		\begin{proposition}\label{prop: Lp-Lq}
			Let $1 \leq q \leq r \leq \infty$ and $u_0 \in L^q(\mathbb{M})$.  Assume that the heat kernel $p_t(\cdot, \cdot)$ satisfies (A1), then  for $\alpha \in(0,1]$ and $t>0$, we have
			\begin{align}\label{L^p-L^q}
				\left\|e^{-t \mathcal{L}^\alpha}u_0\right\|_{L^r(\mathbb{M})} \lesssim t^{-\frac{\beta}{2 \alpha}(\frac{1}{q}-\frac{1}{r}) }\|u_0\|_{L^q(\mathbb{M})}
			\end{align}

		\end{proposition} 
		\section{Comparison Principle}\label{sec3}
		In this section, we establish a comparison principle
		for mild solutions of the semilinear evolution equation
		\begin{equation}
			\partial_t u+\mathcal{L}^{\alpha}u=-F(u),
			\qquad u(0)=u_0,
		\end{equation}
		where $F(z)=|z|^{p-1}z$ with $p>1$.
		The proof relies on the positivity-preserving and
		contractivity properties of the fractional heat
		semigroup $S_\alpha(t)$ established in Section \ref{sec2}.
		 
	\begin{theorem}[Comparison principle for mild solutions]\label{thm:comparison}
		Assume $S_\alpha(t)$ is positivity preserving and $L^1$-contractive.  Let $u,v\in C([0,T];L^1)\cap L^\infty((0,T)\times \M)$ be mild solutions of
		\begin{equation}\label{eq:u1}
			\partial_tu+\mathcal{L}^\alpha u=-|u|^{p-1}u,
			\qquad
			u(0)=f \in L^{1}\cap L^{\infty},
		\end{equation}
		and
		\begin{equation}\label{eq:v1}
			\partial_tv+\mathcal{L}^\alpha v=-|v|^{p-1}v,
			\qquad
			v(0)=g\in L^{1}\cap L^{\infty},
		\end{equation}
		respectively.  If $ 
		f\le g$  a.e. on $\mathbb{M}, $ then $u(t)\le v(t)$ a.e. on $\mathbb{M}$ for every $ t\in[0,T]$. In particular, if $
		f\ge0$ then $  u(t)\ge0.$
		
	\end{theorem}
	\begin{proof}
		Choose $R_0$ with $|u|,|v|\le R_0$  set   $  G(r):=cr-F(r)$, where $c\geq pR_0^{p-1}$. Then 
		$0\leq G'(r)=c-p|r|^{p-1}\leq c$ for $|r|\leq R_0.
		$ Then the function $G$ is increasing and $c$-Lipschitz on this interval $R_0$.  By the variation of constants formula for the semigroup $e^{-ct}S_\alpha(t)$, the mild formulation is equivalent to
		\begin{align*}
			u(t)&=e^{-ct}S_\alpha(t)f
			+\int_0^t e^{-c(t-s)}S_\alpha(t-s)G(u(s))\,ds, \quad \text{and}\\
			v(t)&=e^{-ct}S_\alpha(t)g
			+\int_0^t e^{-c(t-s)}S_\alpha(t-s)G(v(s))\,ds.
		\end{align*}
		Let $w:=u-v$. Since $G$ is nondecreasing,
		$G(u)-G(v)\le c\,w_+$. On the other hand, positivity of  $S_\alpha$  and $f-g\le0$ gives 
		\begin{align*}
			w_+(t)
			&\leq\int_0^t e^{-c(t-s)}
			S_\alpha(t-s)\bigl(G(u(s))-G(v(s))\bigr)_+\,ds\\
			&\leq L_G\int_0^t e^{-c(t-s)}S_\alpha(t-s)w_+(s)\,ds.
		\end{align*}
		where   $L_G$ is the  Lipschitz constant. Taking $L^1$ norms
		and using $L^1$-contractivity, we have 
		$$\|w_+(t)\|_{L^1}\leq L_G\int_0^t e^{-c(t-s)}\|S_\alpha(t-s)w_+(s)\|_{L^1}\,ds\leq L_G\int_0^t\|w_+(s)\|_{L^1}\,ds,$$
		and Gr\"onwall's inequality gives   $w_+=0$, so hence  $u\leq v$. Comparison
		with the zero solution gives $u\geq0$ when $u_0\geq0$.  Then $F(u)\ge0$ and the mild formula gives 
		\begin{align*}
			0\leq u(t)\leq S_\alpha(t)f. 
		\end{align*}
	\end{proof}

	\section{Well-posedness for $L^q$ initial data}\label{sec4}
	In this section, we investigate the well-posedness  of the following  nonlinear fractional Cauchy problem with nonlinearity of the form $F(z)=|z|^{p-1}z$, i.e., 
	\begin{equation}\label{eq:wp-equation}
		\partial_tu+\mathcal L^\alpha u=\lambda F(u),\qquad
		u(0)=u_0\in L^q(\mathbb M),\qquad \lambda\in\{-1,1\}.
	\end{equation}
	Throughout this section, we assume $0<\alpha\leq1$, $1\leq q<\infty$ and $p>1$.  From the  inequality \eqref{L^p-L^q} in proposition \ref{prop: Lp-Lq}, we can write 
	\begin{equation}\label{eq:wp-smoothing}
		\|S_\alpha(t)f\|_{L^{pq}}\leq C_S t^{-a}\|f\|_{L^q},\qquad
		a:=\frac{\beta  }{2\alpha}
		\left(\frac1q-\frac1{pq}\right)
		=\frac{\beta  (p-1)}{2\alpha pq}.
	\end{equation}
	A mild solution to \eqref{eq:wp-equation} satisfies
	\begin{equation}\label{eq:wp-mild}
		u(t)=S_\alpha(t)u_0+\lambda\mathcal D u(t), \quad \text{where}     \mathcal D u(t):=\int_0^t S_\alpha(t-s)F(u(s))\,ds.
	\end{equation}
	Note that, for real numbers $\xi,\zeta$, the fundamental theorem of calculus gives
	\begin{align*}
		|F(\xi)-F(\zeta)|&=\left|\int_0^1 F'\bigl(\zeta+\sigma(\xi-\zeta)\bigr)
		(\xi-\zeta)\,d\sigma\right|\\
		&\leq p\int_0^1|\zeta+\sigma(\xi-\zeta)|^{p-1}
		|\xi-\zeta|\,d\sigma\\
		&\leq C_p\bigl(|\xi|^{p-1}+|\zeta|^{p-1}\bigr)|\xi-\zeta|.
	\end{align*}
	Since $\frac1q=\frac{p-1}{pq}+\frac1{pq}$, H\"older's inequality yields
	\begin{align}
		\|F(u)-F(v)\|_{L^q}
		&\leq C_p\bigl(\||u|^{p-1}(u-v)\|_{L^q}
		+\||v|^{p-1}(u-v)\|_{L^q}\bigr)\nonumber\\
		&\leq C_p\bigl(\||u|^{p-1}\|_{L^{pq/(p-1)}}
		+\||v|^{p-1}\|_{L^{pq/(p-1)}}\bigr)
		\|u-v\|_{L^{pq}}\nonumber\\
		&=C_p\bigl(\|u\|_{L^{pq}}^{p-1}
		+\|v\|_{L^{pq}}^{p-1}\bigr)\|u-v\|_{L^{pq}}.
		\label{eq:wp-lipschitz}
	\end{align}

	\subsection{\texorpdfstring{Supercritical range:}{Subcritical range: local solutions for arbitrary Lq data}}
	Let 
	\begin{equation}\label{eq:wp-super-range}
		\begin{cases}
			1+\dfrac{2\alpha q}{\beta  }<p<
			\dfrac{\beta  }{\beta  -2\alpha q},
			&\beta  >2\alpha q,\\[6pt]
			p>1+\dfrac{2\alpha q}{\beta  },
			&\beta  \leq2\alpha q.
		\end{cases}
	\end{equation}
	and set  $ \theta:=\frac{1-a}{p-1}.$ Then 
	$ \theta>0\iff a<1 \iff (\beta  -2\alpha q)p<\beta.$ On the other hand
	$$
	\theta<a
	\iff\frac{1-a}{p-1}<a
	\iff 1<pa
	\iff 1<\frac{\beta  (p-1)}{2\alpha q}
	\iff p>1+\frac{2\alpha q}{\beta  }$$
	and
	$$p\theta<1
	\iff p(1-a)<p-1
	\iff 1<pa
	\iff p>1+\frac{2\alpha q}{\beta  }.
	$$
	Thus  the supercritical ranges \eqref{eq:wp-super-range} gives $0<a<1$, $0<\theta<a$ and
	$p\theta<1$. Define the Banach space
	\begin{equation}\label{eq:wp-global-space}
		\mathcal M_\theta:=\bigl\{u\in C((0,\infty);L^{pq}):\;
		\|u\|_{\mathcal M_\theta}<\infty
		\bigr\},~~ \text{where}
	\end{equation}
	$$\|u\|_{\mathcal M_\theta}:=
	\sup_{t>0}t^\theta\|u(t)\|_{L^{pq}}.$$
	
	\begin{theorem}\label{thm:wp-global}
		Let $p$ satisfies \eqref{eq:wp-super-range}.  Then there exists $\varepsilon>0$,  such that   for  $u_0\in L^q$ with  
		\begin{equation}\label{eq:wp-data-small}
			K_0:=\sup_{t>0}t^\theta\|S_\alpha(t)u_0\|_{L^{pq}}
			\leq\varepsilon,
		\end{equation}
		the system \eqref{eq:wp-equation} has a global mild solution
		\[
		u\in C([0,\infty);L^q)\cap\mathcal M_\theta,\qquad
		\|u\|_{\mathcal M_\theta}\leq2K_0.
		\]
		
	\end{theorem}
	
	\begin{proof}
		Let us define
		\[
		N_\lambda u (t)=S_\alpha(t)u_0+\lambda\mathcal D u(t),\quad \text{where}  \quad    
		\mathcal D u(t)=\int_0^t S_\alpha(t-s)F(u(s))\,ds.
		\]
		We show linear, nonlinear, and difference estimate separately. 
		%
		For the linear estimate, by the assumption \eqref{eq:wp-data-small},
		we immediately obtain
		\begin{equation}\label{linear-supercritical}
			\|S_\alpha(\cdot)u_0\|_{M_\theta}
			=\sup_{t>0}t^\theta
			\|S_\alpha(t)u_0\|_{L^{pq}}
			=K_0\leq\varepsilon.
		\end{equation}
		Moreover, by the smoothing estimate \eqref{eq:wp-smoothing} and the strong continuity of the semigroup on $L^{pq}$, we have
		$S_\alpha(\cdot)u_0\in C((0,\infty);L^{pq})$.

		For the nonlinear estimate, by Minkowski's inequality and estimate \eqref{eq:wp-smoothing}, we have
		\begin{align}
			\|\mathcal D u(t)\|_{L^{pq}}
			&\leq\int_0^t\|S_\alpha(t-s)F(u(s))\|_{L^{pq}}\,ds\nonumber\\
			&\leq C_S\int_0^t(t-s)^{-a}\|F(u(s))\|_{L^q}\,ds\nonumber\\
			&=C_S\int_0^t(t-s)^{-a}\|u(s)\|_{L^{pq}}^p\,ds\nonumber\\
			&=C_S\int_0^t(t-s)^{-a}s^{-p\theta}
			\bigl(s^\theta\|u(s)\|_{L^{pq}}\bigr)^p\,ds\nonumber\\
			&\leq C_S\|u\|_{\mathcal M_\theta}^p
			\int_0^t(t-s)^{-a}s^{-p\theta}\,ds\nonumber\\
			&=C_S\|u\|_{\mathcal M_\theta}^p
			t^{1-a-p\theta}\int_0^1(1-\sigma)^{-a}\sigma^{-p\theta}\,d\sigma
			\quad(s=t\sigma)\nonumber\\
			&=C_S B(1-p\theta,1-a)t^{1-a-p\theta}
			\|u\|_{\mathcal M_\theta}^p.
			\label{eq:wp-super-duhamel}
		\end{align}
		Since $
		1-p\theta>0$ and $ 1-a>0,$ so the beta integral is finite. Again since 
		$
		(p-1)\theta=1-a \implies 
		1-a-p\theta+\theta=0,$
		therefore
		$t^\theta t^{1-a-p\theta}=1.$ With $C_0=C_S B(1-p\theta,1-a)$, we consequently obtain
		$$
		\|\mathcal D u\|_{\mathcal M_\theta}
		=\sup_{t>0}t^\theta\|\mathcal D u(t)\|_{L^{pq}}
		\leq C_0\|u\|_{\mathcal M_\theta}^p$$
		and \begin{align}
			\|N_\lambda u\|_{\mathcal M_\theta}
			&\leq\|S(\cdot)u_0\|_{\mathcal M_\theta}
			+|\lambda|\|\mathcal D u\|_{\mathcal M_\theta}\leq K_0+C_0\|u\|_{\mathcal M_\theta}^p.
			\label{eq:wp-global-map}
		\end{align}
		
		Again, using the estimate \eqref{eq:wp-lipschitz} at each time $s$, we have
		\begin{align}
			&t^\theta\|N_\lambda u(t)-N_\lambda v(t)\|_{L^{pq}}\nonumber\\
			&\quad\leq t^\theta\int_0^t
			\|S_\alpha(t-s)(F(u(s))-F(v(s)))\|_{L^{pq}}\,ds\nonumber\\
			&\quad\leq C_S t^\theta\int_0^t(t-s)^{-a}
			\|F(u(s))-F(v(s))\|_{L^q}\,ds\nonumber\\
			&\quad\leq C_SC_p t^\theta\int_0^t(t-s)^{-a}
			\bigl(\|u(s)\|_{L^{pq}}^{p-1}
			+\|v(s)\|_{L^{pq}}^{p-1}\bigr)
			\|u(s)-v(s)\|_{L^{pq}}\,ds\nonumber\\
			&\quad\leq C_SC_p\bigl(\|u\|_{\mathcal M_\theta}^{p-1}
			+\|v\|_{\mathcal M_\theta}^{p-1}\bigr)
			\|u-v\|_{\mathcal M_\theta}
			t^\theta\int_0^t(t-s)^{-a}s^{-(p-1)\theta}s^{-\theta}\,ds
			\nonumber\\
			&\quad=C_SC_p\bigl(\|u\|_{\mathcal M_\theta}^{p-1}
			+\|v\|_{\mathcal M_\theta}^{p-1}\bigr)
			\|u-v\|_{\mathcal M_\theta}
			t^{1-a-p\theta+\theta}
			\int_0^1(1-\sigma)^{-a}\sigma^{-p\theta}\,d\sigma
			\nonumber\\
			&\quad=C_1\bigl(\|u\|_{\mathcal M_\theta}^{p-1}
			+\|v\|_{\mathcal M_\theta}^{p-1}\bigr)
			\|u-v\|_{\mathcal M_\theta},
			\label{eq:wp-global-difference-pointwise}
		\end{align}
		where $C_1=C_SC_pB(1-p\theta,1-a)$. Taking the supremum over $t>0$
		gives
		\begin{equation}\label{eq:wp-global-difference}
			\|N_\lambda u-N_\lambda v\|_{\mathcal M_\theta}
			\leq C_1\bigl(\|u\|_{\mathcal M_\theta}^{p-1}
			+\|v\|_{\mathcal M_\theta}^{p-1}\bigr)
			\|u-v\|_{\mathcal M_\theta}.
		\end{equation}

		Let $C=\max\{C_0,C_1\}$ and choose $\varepsilon>0$ such that $
		2C(2\varepsilon)^{p-1}\leq\frac12.
		$ For $K_0>0$, set $R=2K_0$ and
		\[
		\mathcal B_R:=\{u\in\mathcal M_\theta:
		\|u\|_{\mathcal M_\theta}\leq R\}.
		\]
		Since $R\leq2\varepsilon$, we have $CR^{p-1}\leq1/4$. Hence, for $u,v\in\mathcal B_R$, we get
		\begin{align*}
			& \|N_\lambda u\|_{\mathcal M_\theta}
			\leq K_0+CR^p
			=\frac R2+(CR^{p-1})R
			\leq \frac{3R}{4}\leq R,\\
			& \|N_\lambda u-N_\lambda v\|_{\mathcal M_\theta}
			\leq C(R^{p-1}+R^{p-1})\|u-v\|_{\mathcal M_\theta} \leq\frac12\|u-v\|_{\mathcal M_\theta}.
		\end{align*}
		This shows that for  sufficiently small   initial data, $N_\lambda$ maps $\mathcal{M}_\theta$ into itself.  Also,   the map $N_\lambda$ is a contraction mapping on the ball $\mathcal{B}_R$ around the origin in the Banach space $\mathcal{M}_\theta$. 
		Hence, by the Banach fixed-point theorem, there
		exists a unique fixed point $u^*\in \mathcal{B}_R$ of
		$N_\lambda$, satisfying
		\[
		u^*(t)=S_\alpha(t)u_0+\lambda  \mathcal D u^*(t),
		\qquad t>0,
		\]
		and $ 
		\|u^*\|_{M_\theta}\leq 2K_0.
		$  It remains to show that
		$u^*\in C([0,\infty);L^q)$.
		Using the $L^q$-contractivity of the semigroup,
		we obtain
		\begin{align*}
			\|\mathcal  D u^*(t)\|_{L^q}
			&\leq \int_0^t
			\|F(u^*(s))\|_{L^q}\,ds\\
			&=\int_0^t\|u^*(s)\|_{L^{pq}}^p\,ds\\
			&\leq \|u^*\|_{M_\theta}^p
			\int_0^t s^{-p\theta}\,ds=\frac{t^{1-p\theta}}{1-p\theta}
			\|u^*\|_{M_\theta}^p.
		\end{align*}
		Since $p\theta<1$, it follows that $ 
		F(u^*)\in L^1((0,T);L^q)
		$ 
		for every $T>0$, and $ 
		\lim_{t\downarrow0}\|Du^*(t)\|_{L^q}=0.
		$ 
		Moreover, by the strong continuity of the
		semigroup on $L^q$ and the continuity property
		of the Duhamel integral, we have $ 
		\mathcal  D u^*\in C([0,T];L^q)
		$ 
		for every $T>0$, where $Du^*(0)=0$. Consequently,
		\[
		u^*\in C([0,\infty);L^q)\cap M_\theta,
		\qquad u^*(0)=u_0.
		\]
		This completes the proof of the theorem.
		
	\end{proof}

	\begin{remark}
		Let $
		q_c:=\frac{\beta(p-1)}{2\alpha}.
		$
		Under the restrictions on $p$ in \eqref{eq:wp-super-range},
		we have $q<q_c<pq$. By the smoothing estimate, we obtain
		\[
		\|S_\alpha(t)u_0\|_{L^{pq}}
		\lesssim
		t^{-\frac{\beta}{2\alpha}
			\left(\frac{1}{q_c}-\frac{1}{pq}\right)}
		\|u_0\|_{L^{q_c}}
		=t^{-\theta}\|u_0\|_{L^{q_c}}.
		\]
		Consequently,
		\[
		K_0=\sup_{t>0}t^\theta
		\|S_\alpha(t)u_0\|_{L^{pq}}
		\lesssim \|u_0\|_{L^{q_c}}.
		\]
		Therefore, the smallness condition in Theorem \eqref{thm:wp-global}
		is satisfied whenever $u_0\in L^q(\M)\cap L^{q_c}(\M)$
		and $\|u_0\|_{L^{q_c}}$ is sufficiently small.
		Note that smallness of the $L^q$ norm alone does not,
		in general, imply the required smallness condition.
	\end{remark}

	\subsection{\texorpdfstring{Subcritical range:}{Subcritical range: local solutions for arbitrary Lq data}}
	Let $ 1<p<1+\frac{2\alpha q}{\beta  }.$
	Then 
	$
	pa=\frac{\beta  (p-1)}{2\alpha q}<1 $ and $ 
	0<a=\frac{pa}{p}<pa<1.
	$
	In particular,
	\begin{equation}\label{eq:wp-delta}
		\delta:=1-pa
		=1-\frac{\beta  (p-1)}{2\alpha q}>0.
	\end{equation}
	For $T>0$, define the evolution  space
	\begin{equation}\label{eq:wp-local-space}
		\mathcal M_{T}:=\bigl\{u\in C([0,T];L^q)
		\cap C((0,T];L^{pq}): 
		\|u\|_{\mathcal M_{T}}<\infty
		\bigr\},
	\end{equation} where $$\|u\|_{\mathcal M_{T}}:=
	\sup_{0\leq t\leq T}\|u(t)\|_{L^q}
	+\sup_{0<t\leq T}t^a\|u(t)\|_{L^{pq}}.$$

	\begin{theorem}[Local solution]\label{thm:wp-local}
		Let $ 1<p<1+\frac{2\alpha q}{\beta  }.$ Then for every $u_0\in L^q$ and  
		$\lambda\in\{-1,1\}$, there exists $T>0$ and a unique mild solution  $u\in\mathcal M_{T}$ of \eqref{eq:wp-equation}.  
	\end{theorem}
	
	\begin{proof}
		Recall $N_\lambda u=S_\alpha(\cdot)u_0+\lambda\mathcal D u$ as in
		\eqref{eq:wp-mild}.   By contractivity and the inequality \eqref{eq:wp-smoothing}, we have
		\begin{align*}
			& \sup_{0\leq t\leq T}\|S_\alpha(t)u_0\|_{L^q}
			\leq\|u_0\|_{L^q},     \text{and}\nonumber\\
			&\sup_{0<t\leq T}t^a\|S_\alpha(t)u_0\|_{L^{pq}}
			\leq C_S\sup_{0<t\leq T}t^a t^{-a}\|u_0\|_{L^q}
			=C_S\|u_0\|_{L^q}.
		\end{align*}
		Therefore
		\begin{align}\|S_\alpha(\cdot)u_0\|_{\mathcal M_{T}}
			&\leq(1+C_S)\|u_0\|_{L^q}
			=C_L\|u_0\|_{L^q},\qquad C_L:=1+C_S.
			\label{eq:wp-local-linear}
		\end{align}
		Moreover, by the strong continuity of the semigroup
		on $L^q$ and the smoothing estimate  \eqref{eq:wp-smoothing}, together
		with the strong continuity of the semigroup on
		$L^{pq}$, we have
		\[
		S_\alpha(\cdot)u_0
		\in C([0,T];L^q)\cap C((0,T];L^{pq}).
		\]
		Consequently, $S_\alpha(\cdot)u_0\in M_T$. For the nonlinear estimate in $L^{pq}$, we see that 
		\begin{align}
			\|\mathcal D u(t)\|_{L^{pq}}
			&\leq\int_0^t\|S_\alpha(t-s)F(u(s))\|_{L^{pq}}\,ds\nonumber\\
			&\leq C_S\int_0^t(t-s)^{-a}\|F(u(s))\|_{L^q}\,ds\nonumber\\
			&=C_S\int_0^t(t-s)^{-a}\|u(s)\|_{L^{pq}}^p\,ds\nonumber\\
			&=C_S\int_0^t(t-s)^{-a}s^{-pa}
			\bigl(s^a\|u(s)\|_{L^{pq}}\bigr)^p\,ds\nonumber\\
			&\leq C_S\|u\|_{\mathcal M_{T}}^p
			\int_0^t(t-s)^{-a}s^{-pa}\,ds\nonumber\\
			&=C_S\|u\|_{\mathcal M_{T}}^p t^{1-a-pa}
			\int_0^1(1-\sigma)^{-a}\sigma^{-pa}\,d\sigma
			\quad(s=t\sigma)\nonumber\\
			&=C_S B(1-pa,1-a)t^{1-a-pa}\|u\|_{\mathcal M_{T}}^p.
			\label{eq:wp-local-duhamel}
		\end{align}
		Both $1-pa>0$ and $1-a>0$, so the beta integral is finite. Multiplying
		by $t^a$ both sides and then taking the supremum over $0<t\leq T$, we have
		$$
		t^a\|\mathcal D u(t)\|_{L^{pq}}\leq C_SB(1-pa,1-a)t^{a+1-a-pa}
		\|u\|_{\mathcal M_{T}}^p =C_SB(1-pa,1-a)t^\delta\|u\|_{\mathcal M_{T}}^p.
		$$
		Therefore
		\begin{align}
			\sup_{0<t\leq T}t^a\|\mathcal D u(t)\|_{L^{pq}}
			&\leq C_SB(1-pa,1-a)T^\delta\|u\|_{\mathcal M_{T}}^p.
			\label{eq:wp-local-weighted}
		\end{align}
		For nonlinear estimate in $L^q$, using the $L^q$ contraction property instead of smoothing, we have
		\begin{align}
			\|\mathcal D u(t)\|_{L^q}
			&\leq\int_0^t\|F(u(s))\|_{L^q}\,ds
			=\int_0^t\|u(s)\|_{L^{pq}}^p\,ds\nonumber\\
			&\leq\|u\|_{\mathcal M_{T}}^p\int_0^t s^{-pa}\,ds =\frac{t^{1-pa}}{1-pa}\|u\|_{\mathcal M_{T}}^p
			=\frac{t^\delta}{\delta}\|u\|_{\mathcal M_{T}}^p.
			\label{eq:wp-local-q}
		\end{align}
		Consequently,
		$$ \|\mathcal D u\|_{\mathcal M_{T}}
		\leq\left(\frac1\delta+C_SB(1-pa,1-a)\right)
		T^\delta\|u\|_{\mathcal M_{T}}^p=C_0T^\delta\|u\|_{\mathcal M_{T}}^p$$
		and thus
		\begin{align}
			\|N_\lambda u\|_{\mathcal M_{T}}
			&\leq\|S_\alpha(\cdot)u_0\|_{\mathcal M_{T}}
			+\|\mathcal D u\|_{\mathcal M_{T} } \leq C_L\|u_0\|_{L^q}+C_0T^\delta\|u\|_{\mathcal M_{T}}^p.
			\label{eq:wp-local-map}
		\end{align}
		Moreover, since $pa<1$, we have
		\[
		\int_0^T\|F(u(s))\|_{L^q}\,ds
		\leq \|u\|_{M_T}^p\int_0^T s^{-pa}\,ds
		=\frac{T^\delta}{\delta}\|u\|_{M_T}^p
		<\infty.
		\]
		Thus, by the strong continuity of the semigroup
		on $L^q$ and the continuity property of the
		Duhamel integral, we obtain $ 
		\mathcal Du\in C([0,T];L^q),$ $ \mathcal Du(0)=0.$  Furthermore, since $a<1$ and $pa<1$, the smoothing estimate \eqref{eq:wp-smoothing} and the strong continuity of the
		semigroup imply that $ 
		\mathcal Du\in C((0,T];L^{pq}).
		$ 
		Consequently, $\mathcal D u\in M_T$.

		Similarly, for $u,v\in\mathcal M_{T}$,  from \eqref{eq:wp-lipschitz}, we have  
		\begin{align}
			&t^a\|N_\lambda u(t)-N_\lambda v(t)\|_{L^{pq}}\nonumber\\
			&\quad\leq t^a\int_0^t
			\|S_\alpha(t-s)(F(u(s))-F(v(s)))\|_{L^{pq}}\,ds\nonumber\\
			&\quad\leq C_S t^a\int_0^t(t-s)^{-a}
			\|F(u(s))-F(v(s))\|_{L^q}\,ds\nonumber\\
			&\quad\leq C_SC_p t^a\int_0^t(t-s)^{-a}
			\bigl(\|u(s)\|_{L^{pq}}^{p-1}+\|v(s)\|_{L^{pq}}^{p-1}\bigr)
			\|u(s)-v(s)\|_{L^{pq}}\,ds\nonumber\\
			&\quad\leq C_SC_p  \left[\|u\|_{\mathcal M_{T}}^{p-1}
			+\|v\|_{\mathcal M_{T}}^{p-1}\right]  \|u-v\|_{\mathcal M_{T}}
			t^a\int_0^t(t-s)^{-a}s^{-(p-1)a}s^{-a}\,ds
			\nonumber\\
			&\quad=C_SC_p  \left[\|u\|_{\mathcal M_{T}}^{p-1}
			+\|v\|_{\mathcal M_{T}}^{p-1}\right]  \|u-v\|_{\mathcal M_{T}}t^{1-pa}
			\int_0^1(1-\sigma)^{-a}\sigma^{-pa}\,d\sigma
			\nonumber\\
			&\quad=C_SC_pB(1-pa,1-a)t^\delta  \left[\|u\|_{\mathcal M_{T}}^{p-1}
			+\|v\|_{\mathcal M_{T}}^{p-1}\right]  \|u-v\|_{\mathcal M_{T}}.
			\label{eq:wp-local-difference-weighted}
		\end{align}
		For difference estimate in $L^q$, in a similar fashion  we have
		\begin{align}\label{111}\nonumber
			\|N_\lambda u(t)-N_\lambda v(t)\|_{L^q}
			&\leq\int_0^t\|F(u(s))-F(v(s))\|_{L^q}\,ds\\\nonumber
			&\leq C_p\int_0^t
			\bigl(\|u(s)\|_{L^{pq}}^{p-1}+\|v(s)\|_{L^{pq}}^{p-1}\bigr)
			\|u(s)-v(s)\|_{L^{pq}}\,ds\\\nonumber
			&\leq C_p \left[\|u\|_{\mathcal M_{T}}^{p-1}
			+\|v\|_{\mathcal M_{T}}^{p-1}\right]  \|u-v\|_{\mathcal M_{T}} \int_0^t s^{-pa}\,ds\\
			&=\frac{C_p}{\delta}t^\delta  \left[\|u\|_{\mathcal M_{T}}^{p-1}
			+\|v\|_{\mathcal M_{T}}^{p-1}\right]  \|u-v\|_{\mathcal M_{T}}.
		\end{align}
		Adding \eqref{eq:wp-local-difference-weighted} and \eqref{111}, and    taking their suprema yields
		\begin{align}
			\|N_\lambda u-N_\lambda v\|_{\mathcal M_{T}}
			&\leq C_p\left(\frac1\delta+C_SB(1-pa,1-a)\right)
			T^\delta \left[\|u\|_{\mathcal M_{T}}^{p-1}
			+\|v\|_{\mathcal M_{T}}^{p-1}\right]  \|u-v\|_{\mathcal M_{T}}\nonumber\\
			&=C_1T^\delta \left[\|u\|_{\mathcal M_{T}}^{p-1}
			+\|v\|_{\mathcal M_{T}}^{p-1}\right]  \|u-v\|_{\mathcal M_{T}}.
			\label{eq:wp-local-difference}
		\end{align}
		Let $C=\max\{C_0,C_1\}$, take $u_0\ne0$, and set $
		R:=2C_L\|u_0\|_{L^q}$ and $
		0<T\leq\min\left\{1,
		\left(\frac1{4CR^{p-1}}\right)^{1/\delta}\right\}.$
		Then $CT^\delta R^{p-1}\leq1/4$. On the closed ball
		$\mathcal B_R=\{u\in\mathcal M_{T}:
		\|u\|_{\mathcal M_{T}}\leq R\}$, we have
		\begin{align*}
			\|N_\lambda u\|_{\mathcal M_{T}}
			&\leq C_L\|u_0\|_{L^q}+CT^\delta R^p\leq R,\\
			\|N_\lambda u-N_\lambda v\|_{\mathcal M_{T}}
			&\leq CT^\delta(R^{p-1}+R^{p-1})\|u-v\|_{\mathcal M_{T}}\leq\frac12\|u-v\|_{\mathcal M_{T}}.
		\end{align*}
		Hence, by the Banach fixed-point theorem,
		there exists a unique fixed point $u^*\in \mathcal B_R$
		of $N_\lambda$, satisfying
		\[
		u^*(t)=S_\alpha(t)u_0+\lambda Du^*(t),
		\qquad 0\leq t\leq T.
		\]
		Since $u^*\in M_T$ and
		$F(u^*)\in L^1((0,T);L^q)$, it follows that
		$u^*$ is a mild solution of \eqref{eq:wp-equation}.

	\end{proof}
	
	\subsection{Local to global nonnegative solutions for $\lambda=-1$ for any $p>1$:}
	
	In this subsection, we see that  for  $\lambda=-1$, a global $L^1$ result exists for every $p>1$, including the critical and supercritical exponents.  
	
	\begin{theorem}[Global absorption solutions]\label{thm:wp-absorption}
		Assume in addition that $e^{-s\mathcal L^\alpha}$ is conservative. Then for every
		$p>1$ and $0\leq u_0\in L^1(\mathbb M)$, the problem
		\begin{align}\label{11}
			\partial_tu+\mathcal L^\alpha u=-u^p,\qquad u(0)=u_0,
		\end{align}
		has a unique global nonnegative mild solution
		$u\in C([0,\infty);L^1)$. For each $T<\infty$,
		$u^p\in L^1((0,T)\times\mathbb M)$, and
		\begin{equation}\label{eq:wp-absorption-mass}
			\int_{\mathbb M}u(t)\,d\mu
			+\int_0^t\int_{\mathbb M}u(s)^p\,d\mu\,ds
			=\int_{\mathbb M}u_0\,d\mu.
		\end{equation}
		Moreover,
		\begin{equation}\label{eq:wp-absorption-domination}
			0\leq u(t)\leq S_\alpha(t)u_0,\qquad
			\|u(t)\|_{L^\infty}
			\leq C t^{-\beta  /(2\alpha)}\|u_0\|_{L^1},
			\quad t>0.
		\end{equation}
		
	\end{theorem}
	
	\begin{proof}

		\underline{\textit{Step 1: bounded initial data and the local calculation:}}
		Let $0\leq f\in L^1\cap L^\infty$. 
		Now consider the Banach space
		\[
		\mathcal M_T   
		:=C([0,T];L^1)\cap L^\infty((0,T)\times\mathbb M)
		\]
		equipped with the norm $$
		\|u\|_{\mathcal M_T   }
		:=\sup_{0\leq t\leq T}\|u(t)\|_{L^1}
		+\mathop{\mathrm{ess\,sup}}_{0<t<T}\|u(t)\|_{L^\infty}.$$
		Since $ \|F(u)\|_{L^1}\leq\|u\|_{L^\infty}^{p-1}\|u\|_{L^1}$ {and} $ \|F(u)\|_{L^\infty}=\|u\|_{L^\infty}^p$, we have
		\begin{align*}
			\|F(u)-F(v)\|_{L^r} &\leq C_p\bigl(\|u\|_{L^\infty}^{p-1}+\|v\|_{L^\infty}^{p-1}\bigr)\|u-v\|_{L^r}
		\end{align*}
		for $r=1,\infty$. Therefore, if $\|u\|_{\mathcal M_T}, \|v\|_{\mathcal M_T   }\leq R$, then contractivity  of $e^{-s\mathcal L^\alpha}$  gives $$ \|S_\alpha(\cdot)f\|_{\mathcal M_T   }
		\leq\|f\|_{L^1}+\|f\|_{L^\infty}$$ and 
		\begin{align*}
			\|\mathcal D u\|_{\mathcal M_T   }
			&\leq\int_0^T\bigl(\|F(u(s))\|_{L^1}
			+\|F(u(s))\|_{L^\infty}\bigr)\,ds\\
			&\leq\int_0^T\|u(s)\|_{L^\infty}^{p-1}
			\bigl(\|u(s)\|_{L^1}+\|u(s)\|_{L^\infty}\bigr)\,ds\leq TR^p.
		\end{align*}
		Similarly
		\begin{align*}
			\|\mathcal D u-\mathcal D v\|_{\mathcal M_T   }
			&\leq C_p\int_0^T
			\left(\|u(s)\|_{L^\infty}^{p-1}+\|v(s)\|_{L^\infty}^{p-1}\right) 
			\bigl(\|u(s)-v(s)\|_{L^1}+\|u(s)-v(s)\|_{L^\infty}\bigr)\,ds\\
			&\leq2C_pTR^{p-1}\|u-v\|_{\mathcal M_T   }.
		\end{align*}
		Choose $R=2(\|f\|_{L^1}+\|f\|_{L^\infty})$ and $T>0$ such that  $ TR^{p-1}\leq\frac14$ and $ 2C_pTR^{p-1}\leq\frac12.
		$
		Then for the   map $N_-u=S_\alpha f-\mathcal D u$, where $$ \mathcal D u(t)=\int_0^t S_\alpha(t-s)F(u(s))\,ds,$$ the preceding bounds give
		\begin{align*}
			& \|N_-u\|_{\mathcal M_T   }
			\leq \frac R2+TR^p
			\leq\frac R2+\frac R4\leq R,\\
			& \|N_-u-N_-v\|_{\mathcal M_T   }
			\leq\frac12\|u-v\|_{\mathcal M_T   }
		\end{align*}
		and the fixed-point theorem gives a local  mild solution.
		
		\underline{\textit{Step 2: comparison for bounded mild solutions:}}
		Let $u,v$ be bounded  mild solutions  to \eqref{11} on a common interval $[0,T]$ with respective data $f,g \in L^{1}\cap L^{\infty}$, and suppose $0\leq f\leq g$.  Then by the comparison principle in Theorem \ref{thm:comparison} we have 
		\begin{align}\label{eq:wp-bounded-domination}
			u(t)\le v(t),\qquad 0\le u(t)\le S_\alpha(t)f, \quad 0\le t\le T.
		\end{align}
		
		\underline{\textit{Step 3: mass identity and global continuation:}}
		For
		$h\geq0$ in $L^1$,  the conservativity gives  
		\begin{align*}
			\int_{\mathbb M}S_\alpha(t)h(x)\,d\mu(x)
			&=\int_{\mathbb M}h(y)
			\left(\int_{\mathbb M}K_{\alpha,t}^{\mathcal L}(x,y)
			\,d\mu(x)\right)\,d\mu(y)=\int_{\mathbb M}h\,d\mu.
		\end{align*}
		Now applying Tonelli's theorem, we obtain
		\begin{align}
			\int_{\mathbb M}f\,d\mu
			&=\int_{\mathbb M}S_\alpha(t)f\,d\mu =\int_{\mathbb M}u(t)\,d\mu
			+\int_{\mathbb M}\int_0^tS_\alpha(t-s)u(s)^p\,ds\,d\mu\nonumber\\
			&=\int_{\mathbb M}u(t)\,d\mu
			+\int_0^t\int_{\mathbb M}u(s)^p\,d\mu\,ds.
			\label{eq:wp-bounded-mass}
		\end{align}
		In particular, $
		\|u(t)\|_{L^1}\leq\|f\|_{L^1}$ and   
		$ \|u(t)\|_{L^1}+\|u(t)\|_{L^\infty}
		\leq\|f\|_{L^1}+\|f\|_{L^\infty}.
		$
		%
		Set \(K=\|f\|_{L^1}+\|f\|_{L^\infty}\). By the local existence result in Step 1, there exists \(\tau_K>0\), depending only on \(K\) and the fixed parameters of the equation, such that any initial datum \(g\in L^1(\mathbb M)\cap L^\infty(\mathbb M)\) satisfying \(\|g\|_{L^1}+\|g\|_{L^\infty}\le K\) generates a local bounded solution on \([0,\tau_K]\). On the other hand, the estimates established above imply that
		\[
		\|u(t)\|_{L^1}+\|u(t)\|_{L^\infty}
		\leq\|f\|_{L^1}+\|f\|_{L^\infty}= K
		\]
		throughout the interval of existence. Hence, at any time \(T\) for which the solution has been constructed, the function \(u(T)\) can be used as new initial data, and the local existence result provides an extension over an interval of length at least \(\tau_K\). By uniqueness of local solutions, these successive extensions agree on their common intervals. Iterating this procedure yields a bounded nonnegative solution on \([0,n\tau_K]\) for every positive integer \(n\), and therefore a global solution on \([0,\infty)\).

		\underline{\textit{Step 4: the $L^1$ contraction calculation for bounded data:}}
		Let $u_f$ and $u_g$ be the solutions for nonnegative bounded $L^1$ data
		$f$ and $g$ respectively.  Let  $h=\max\{f,g\}$. Then the comparison principle gives $
		u_f\leq u_h,  u_g\leq u_h,$ and $
		u_h^p-u_g^p\geq0.
		$ Subtracting the mass identities for $u_h$ and $u_g$ yields
		\begin{align*}
			&\int_{\mathbb M}(u_h(t)-u_g(t))\,d\mu
			+\int_0^t\int_{\mathbb M}(u_h(s)^p-u_g(s)^p)\,d\mu\,ds\\
			&\hspace{30mm}=\int_{\mathbb M}(h-g)\,d\mu
			=\int_{\mathbb M}(f-g)_+\,d\mu.
		\end{align*}
		Consequently,
		\begin{align*}
			\int_{\mathbb M}(u_f(t)-u_g(t))_+\,d\mu
			&\leq\int_{\mathbb M}(u_h(t)-u_g(t))\,d\mu\leq\int_{\mathbb M}(f-g)_+\,d\mu.
		\end{align*}
		Adding these two inequalities, we have 
		\begin{align}
			\|u_f(t)-u_g(t)\|_{L^1}
			&=\int_{\mathbb M}(u_f-u_g)_+\,d\mu
			+\int_{\mathbb M}(u_g-u_f)_+\,d\mu\nonumber\\
			&\leq\int_{\mathbb M}(f-g)_+\,d\mu
			+\int_{\mathbb M}(g-f)_+\,d\mu=\|f-g\|_{L^1}.
			\label{eq:wp-bounded-contraction}
		\end{align}
		
		\underline{\textit{Step 5: approximation of general nonnegative $L^1$ data:}}
		For $0\leq u_0\in L^1$, define
		$
		u_{0,n}:=\min\{u_0,n\}$ and $ u_n:=u_{u_{0,n}}.
		$
		Then
		\begin{align*}
			0\leq u_{0,n}&\leq u_{0,n+1}\leq u_0\implies \|u_0-u_{0,n}\|_{L^1}
			=\int_{\mathbb M}(u_0-n)_+\,d\mu\rightarrow0
		\end{align*}
		and 
		\begin{align*}
			0\leq u_n(t)&\leq u_{n+1}(t)\leq S_\alpha(t)u_0\implies 
			\sup_{0\leq t\leq T}\|u_n(t)-u_m(t)\|_{L^1}
			\leq\|u_{0,n}-u_{0,m}\|_{L^1}\rightarrow0.
		\end{align*}
		Hence for every $T$, $u_n\to u$ in $C([0,T];L^1)$, and this limit
		agrees almost everywhere in space-time with the increasing pointwise limit. Since $$\int_0^T\int_{\mathbb M}u_n^p\,d\mu\,ds
		\leq\|u_{0,n}\|_{L^1}\leq\|u_0\|_{L^1},$$ the mass identities and  monotone convergence theorem then implies 
		\begin{align*}
			\int_0^T\int_{\mathbb M}u^p\,d\mu\,ds
			&=\lim_{n\to\infty}\int_0^T\int_{\mathbb M}u_n^p\,d\mu\,ds
			\leq\|u_0\|_{L^1},     \text{and}\\
			\int_0^T\|u^p-u_n^p\|_{L^1}\,ds
			&=\int_0^T\int_{\mathbb M}u^p\,d\mu\,ds
			-\int_0^T\int_{\mathbb M}u_n^p\,d\mu\,ds
			\rightarrow0.
		\end{align*}
		Now 
		\begin{align*}
			&\sup_{0\leq t\leq T}
			\left\|S_\alpha(t)u_{0,n}-\int_0^tS_\alpha(t-s)u_n(s)^p\,ds
			-S_\alpha(t)u_0+\int_0^tS_\alpha(t-s)u(s)^p\,ds\right\|_{L^1}\\
			&\quad\leq\|u_{0,n}-u_0\|_{L^1}
			+\sup_{0\leq t\leq T}\int_0^t
			\|S_\alpha(t-s)(u_n(s)^p-u(s)^p)\|_{L^1}\,ds\\
			&\quad\leq\|u_{0,n}-u_0\|_{L^1}
			+\int_0^T\|u_n(s)^p-u(s)^p\|_{L^1}\,ds
			\longrightarrow0.
		\end{align*}
		Thus
		\[
		u(t)=S(t)u_0-\int_0^t S_\alpha(t-s)u(s)^p\,ds,
		\qquad u\in C([0,T];L^1).
		\]
		Letting $n\to\infty$ in the bounded-data mass identity gives
		\begin{align*}
			\int_{\mathbb M}u(t)\,d\mu
			+\int_0^t\int_{\mathbb M}u(s)^p\,d\mu\,ds
			&=\lim_{n\to\infty}
			\left(\int_{\mathbb M}u_n(t)\,d\mu
			+\int_0^t\int_{\mathbb M}u_n(s)^p\,d\mu\,ds\right)\\
			&=\lim_{n\to\infty}\int_{\mathbb M}u_{0,n}\,d\mu
			=\int_{\mathbb M}u_0\,d\mu.
		\end{align*}
		This proves  the required identity \eqref{eq:wp-absorption-mass}. Since $T$ was arbitrary, the solution is global. Moreover, for every $t>0$, we have $ 0\leq u(t)\leq S(t)u_0$ and 
		\begin{align*}
			\|u(t)\|_{L^\infty}
			&\leq\|S_\alpha(t)u_0\|_{L^\infty}
			\leq Ct^{-\beta  /2\alpha}\|u_0\|_{L^1}.
		\end{align*}
		
		To prove uniqueness in the entire class of nonnegative
		mild solutions in $C([0,\infty);L^1(\M))$, let $u$ and $v$
		be two such solutions with the same initial datum $u_0$.
		By the mild formulation, positivity of the semigroup,
		and the smoothing estimate, we have
		\[
		\|u(t)\|_{L^\infty}+\|v(t)\|_{L^\infty}
		\lesssim t^{-\frac{\beta}{2\alpha}}\|u_0\|_{L^1}.
		\]
		Thus, for every $\delta>0$, both solutions are bounded
		on $[\delta,\infty)$. Restarting the mild formulation
		at $t=\delta$ and applying the $L^1$-contraction property
		for bounded mild solutions established in Step 4, we obtain
		\[
		\|u(t)-v(t)\|_{L^1}
		\leq \|u(\delta)-v(\delta)\|_{L^1},
		\qquad t\geq\delta.
		\]
		Letting $\delta\to0^+$ and using the continuity of
		$u$ and $v$ in $L^1(\M)$, we conclude that
		\[
		\|u(t)-v(t)\|_{L^1}
		\leq \|u_0-u_0\|_{L^1}=0
		\]
		and this proves uniqueness.
		
	\end{proof}

	\section{Large time behaviour in the supercritical case}\label{sec5}
	In this section we    investigate  the large-time behavior of the  nonnegative solutions to the semilinear equation  \(\partial_tu+\mathcal L^\alpha u=\lambda u^{p-1}u\)  on $\mathbb{M}$ with  \(p>1\) and \(0<\alpha\leq1\).  
	
	We first consider the ordinary diffusion equation, corresponding to $\alpha=1$, i.e., 
	\begin{align}\label{lambda=-1}
		\left\{\begin{array}{l}
			\partial_t u(x, t)+\mathcal{L} u(x, t)=\lambda |u|^{p-1} u(x, t), \quad(x, t) \in \mathbb{M} \times(0, \infty), \\
			u(x, 0)=u_0(x) \in L^1(\mathbb{M}),
		\end{array}\right.
	\end{align}
	where $p>1$ and $\lambda \in\{-1,1\}$.  For   $\lambda=-1$,  from Theorem \ref{thm:wp-absorption}, we consider global nonnegative mild solutions $u \in C\left([0, \infty) ; L^1(\mathbb{M})\right)$. Using conservativity and Tonelli's theorem, we have 
	\begin{align}\label{mass identity}
		M(t):=\int_{\mathbb{M}} u(x, t) d \mu(x)=M(0)-\int_0^t\|u(s)\|_{L^p}^p d s.
	\end{align}
	Note that, $M$ is nonnegative and non-increasing, and hence $M(t) \rightarrow M_{\infty} \geqslant 0$. Moreover,
	\begin{align}\label{L^p}
		\int_0^{\infty}\|u(s)\|_{L^p}^p d s=M(0)-M_{\infty}<\infty.
	\end{align}

	\begin{theorem}\label{thm:alpha=1}
		Let $0 \leqslant u_0 \in L^1(\mathbb{M}), u_0 \not \equiv 0$, and let $u \in C\left([0, \infty) ; L^1(\mathbb{M})\right)$ be a global nonnegative mild solution of \eqref{lambda=-1} with $\lambda=-1$ and $p>1+\frac 2\beta  $. Then:
		\begin{itemize}
			\item[(1)] $\lim _{t \rightarrow \infty} M(t)=M_{\infty}>0$.
			\item[(2)] For every fixed base point $x_0 \in \mathbb{M}$ and every $q \in[1, \infty)$,
			
			$$
			t^{\frac{\beta  }{2}\left(1-\frac{1}{q}\right)}\left\|u(t)-M_{\infty} p_t\left(\cdot, x_0\right)\right\|_{L^q} \longrightarrow 0 \quad \text { as } t \rightarrow \infty,
			$$
			
			where $p_t$ is the kernel of $e^{-t \mathcal{L}}$.
		\end{itemize}
	\end{theorem} 
	
	\begin{proof}
		By the mass identity \eqref{L^p}, $u(\cdot, t_0)\in L^{p}(\M)$ for almost every $t_0>0$. Since $u\in C([0,\infty);L^{1}(\M))$
		and $u\ge0$, we have $M(t)=\|u(t)\|_{L^{1}}\to M(0)=\|u_0\|_{L^1}>0$ as $t\to0^{+}$, hence
		$\|u(t_0)\|_{L^{1}}>0$ for all sufficiently small $t_0>0$. We may therefore choose $t_0>0$ such that
		\[
		0\ne u(t_0)\in L^{1}(\M)\cap L^{p}(\M).
		\]
		By the time-translation invariance of the equation, $w(s):=u(t_0+s)$, $s\ge0$, is the global
		nonnegative mild solution with initial datum $w(0)=u(t_0)$, and
		\[
		\lim_{s\to\infty}\int_\M w(s)\,d\mu=\lim_{s\to\infty}M(t_0+s)=M_\infty .
		\]
		Thus, to prove $M_\infty>0$ we may assume $0\le u_0\in L^{1}\cap L^{p}$, $u_0\not\equiv0$. The mild solution formula and the  positivity of the semigroup imply that 
		$$
		0 \leqslant u(t)=e^{-t \mathcal{L}} u_0-\int_0^t e^{-(t-s) \mathcal{L}} u(s)^p d s \leqslant e^{-t \mathcal{L}} u_0.
		$$
		Therefore
		\begin{align}\label{H estimate}\nonumber
			\|u(t, \cdot)\|_{L^{p}}^{p} & \leq \left\| e^{-t \mathcal{L}}u_0\right\|_{L^p}^{p} \\ 
			& \leq \min \left\{ t^{-\frac{\beta}{2} \left( p-1\right)}\|u_0\|_{L^1}^{p}, \|u_0\|_{L^p}^p \right\}  =H(t, p, u_0).
		\end{align}
		For fixed $\varepsilon \in(0,1]$,  let  $u^{\varepsilon}=u^{\varepsilon}(x, t)$ be the solution of  the following Cauchy problem
		\begin{align*}
			\begin{cases}\partial_t u(x, t)+\mathcal{L} u(x, t)=\lambda |u|^{p-1}u,   \\ u(x, 0)=\varepsilon u_0(x). \end{cases}
		\end{align*}
		Then the comparison principle Theorem \ref{thm:comparison} implies that $$0 \leq u^{\varepsilon}(x, t) \leq u(x, t)$$ for every $x \in \mathbb{M}$ and $t>0$.  To show $M_{\infty}>0$, it suffices to show that for small $\varepsilon>0$, we have
		$$
		M_{\infty}^{\varepsilon} \equiv \lim _{t \rightarrow \infty} \int_{\mathbb{M}} u^{\varepsilon}(x, t)  d \mu(x)>0.
		$$
		Note that 
		\begin{align}\label{EQ12}
			M_{\infty}^{\varepsilon}=\varepsilon\left\{\int_{\M} u_0(x)  d \mu(x)-\frac{1}{\varepsilon} \int_{0}^{\infty} \int_{\M}\left|u^{\varepsilon}\right|^{p-1} u^{\varepsilon}   d t\;dx\right\}
		\end{align}
		From \eqref{H estimate} we can see that \(H(t, p, \varepsilon u_0)=\varepsilon^{p} H(t, p, u_0)\) and hence
		
		\begin{align*}
			\frac{1}{\varepsilon} \int_{0}^{\infty} \int_{\M} \left|u^{\varepsilon}\right|^{p-1} u^{\varepsilon}   dx dt&= \frac{1}{\varepsilon} \int_{0}^{\infty} \left\|u^{\varepsilon}(t, \cdot)\right\|_{L^p}^p dt \leq \frac{1}{\varepsilon} \int_{0}^{\infty} H(t, p, \varepsilon u_0) d t \\
			& =\varepsilon^{p-1} \int_{0}^{\infty}  H(t, p,  u_0) d t \\
			& =\varepsilon^{p-1} \left [   \int_{0}^{1}  H(t, p,  u_0) d t + \int_{1}^\infty  H(t, p,   u_0) d t \right]\\
			& \leq\varepsilon^{p-1} \left[   \int_{0}^{1}  \|u_0\|_{L^p}^p dt + \int_{1}^\infty   t^{-\frac{\beta}{2} \left( p-1\right)}\|u_0\|_{L^1}^{p} d t \right]\\
			& \leq \varepsilon^{p-1} \to 0   ~\text{as}   ~\varepsilon \to 0,
		\end{align*}
		where in the second last step, the  second integral converges as  $ p>1+\frac{2 }{\beta}.$  Thus we may choose $\varepsilon\in(0,1]$ sufficiently 
		small such that $ 
		C\varepsilon^{p-1}\leq \frac{M(0)}{2}.$
		Consequently,  from \eqref{EQ12}, we obtain
		\[
		M_\infty^\varepsilon
		\geq \frac{\varepsilon}{2}M(0)>0
		\]
		for sufficiently small $\varepsilon > 0$ 	and this completes the proof.
		
		%
		%
		%
		%
		%

		Next we prove   the asymptotic relation  but   for  the case \(q=1\) first.  Fix $t_0>0$ and let $t>t_0$. Then triangle inequality gives
		$$
		\begin{aligned}
			\left\|u(t)-M_{\infty} p_t\left(\cdot, x_0\right)\right\|_{L^1} \leqslant & \left\|u(t)-e^{-\left(t-t_0\right) \mathcal{L}} u\left(t_0\right)\right\|_{L^1} \\
			& +\left\|e^{-\left(t-t_0\right) \mathcal{L}} u\left(t_0\right)-M\left(t_0\right) p_{t-t_0}\left(\cdot, x_0\right)\right\|_{L^1} \\
			& +M\left(t_0\right)\left\|p_{t-t_0}\left(\cdot, x_0\right)-p_t\left(\cdot, x_0\right)\right\|_{L^1} \\
			& +\left|M\left(t_0\right)-M_{\infty}\right|\left\|p_t\left(\cdot, x_0\right)\right\|_{L^1} .
		\end{aligned}
		$$
		Now we estimate each of the term separately. 
		
		\underline{First term:} The mild formula restarted at $t_0$ and the $L^1$ contraction property implies that
		$$
		\left\|u(t)-e^{-\left(t-t_0\right) \mathcal{L}} u\left(t_0\right)\right\|_{L^1}\leqslant \int_{t_0}^t\| e^{-\left(t-s\right) \mathcal{L}} u(s)^p\|_{L^1}d s\leqslant \int_{t_0}^t\|u(s)\|_{L^p}^p d s.
		$$
		
		\underline{Second term:} In the spirit of \cite{GPZ}, we first establish the required linear asymptotic.  For fixed $y \in \mathbb{M}$ and all sufficiently large $t$, symmetry, (A3), and volume doubling give
		$$
		\begin{aligned}
			\left\|p_t(\cdot, y)-p_t\left(\cdot, x_0\right)\right\|_{L^1}&   \leqslant C\left(\frac{d\left(y, x_0\right)}{\sqrt{t}}\right)^{\varepsilon} \frac{1}{\mu(B(y, \sqrt{t}))} \int_{\mathbb{M}} e^{-c d(y, x)^2 / t} d \mu(x)\\& \leqslant C\left(\frac{d\left(y, x_0\right)}{\sqrt{t}}\right)^{\varepsilon} \rightarrow 0 .
		\end{aligned}
		$$
		Then, for any $f \in L^1(\mathbb{M})$ and for $m_f:=\displaystyle \int_{\mathbb{M}} f d \mu$, using dominated convergence theorem, we have 
		$$
		\left\|e^{-t \mathcal{L}} f-m_f p_t\left(\cdot, x_0\right)\right\|_{L^1} \leqslant \int_{\mathbb{M}}|f(y)|\left\|p_t(\cdot, y)-p_t\left(\cdot, x_0\right)\right\|_{L^1} d \mu(y)
		$$
		implies that 
		$$
		\lim _{t \rightarrow \infty}\left\|e^{-t \mathcal{L}} f-m_f p_t\left(\cdot, x_0\right)\right\|_{L^1}=0 .
		$$
		Applying the above estimate  with $f=u\left(t_0\right)$, we have
		$$
		\lim _{t \rightarrow \infty}\left\|e^{-\left(t-t_0\right) \mathcal{L}} u\left(t_0\right)-M\left(t_0\right) p_{t-t_0}\left(\cdot, x_0\right)\right\|_{L^1}=0 .
		$$
		
		\underline{Third term:} Notice that the   kernel difference is given by 
		$$
		p_{t-t_0}\left(\cdot, x_0\right)-p_t\left(\cdot, x_0\right)=-\int_{t-t_0}^t \partial_s p_s\left(\cdot, x_0\right) d s .
		$$
		From Lemma \ref{Lemma}, we have $
		\left\|\partial_s p_s\left(\cdot, x_0\right)\right\|_{L^1}   \leqslant \frac{C}{s} 
		$
		and consequently,
		$$
		M\left(t_0\right)\left\|p_{t-t_0}\left(\cdot, x_0\right)-p_t\left(\cdot, x_0\right)\right\|_{L^1} \leqslant C M\left(t_0\right) \log \frac{t}{t-t_0}.
		$$
		Thus  for fixed $t_0$,
		$$
		\lim _{t \rightarrow \infty} M\left(t_0\right)\left\|p_{t-t_0}\left(\cdot, x_0\right)-p_t\left(\cdot, x_0\right)\right\|_{L^1}=0 .
		$$
		\underline{Fourth term:} The conservativity property yields
		$$
		\left|M\left(t_0\right)-M_{\infty}\right|\left\|p_t\left(\cdot, x_0\right)\right\|_{L^1}=\left|M\left(t_0\right)-M_{\infty}\right| .
		$$ 
		Thus for fixed $t_0$, we finally have 
		$$
		\begin{aligned}
			\limsup _{t \rightarrow \infty}\left\|u(t)-M_{\infty} p_t\left(\cdot, x_0\right)\right\|_{L^1} & \leqslant \int_{t_0}^{\infty}\|u(s)\|_{L^p}^p d s+\left|M\left(t_0\right)-M_{\infty}\right| \\
			& =2\left(M\left(t_0\right)-M_{\infty}\right) .
		\end{aligned}
		$$
		Now letting $t_0 \rightarrow \infty$  we finally have $L^1$ converges as 
		\begin{align}\label{L^1}
			\limsup _{t \rightarrow \infty}\left\|u(t)-M_{\infty} p_t\left(\cdot, x_0\right)\right\|_{L^1} =0.
		\end{align}
		
		For fix $1<q<m<\infty$ and set $\delta=\frac{(1-\frac1q)}{(1-\frac1m)} \in(0,1)$.  Since   \(  u(t, x) \leq e^{-t \mathcal{L}}u_0(x)\), using   the kernel upper bound, together with conservativity, we have 
		$$
		\|u(t)\|_{L^m}+M_{\infty}\left\|p_t\left(\cdot, x_0\right)\right\|_{L^m} \leqslant C t^{-\frac{\beta}{2}\left(1-\frac{1}{m}\right)} .
		$$
		Using the H\"olders inequality for every $q \in[1, m)$, we obtain
		$$
		\begin{aligned}
			\|u(t)-M_{\infty} p_t\left(\cdot, x_0\right)\|_{L^q} & \leqslant\|u(t)-M_{\infty} p_t\left(\cdot, x_0\right)\|_{L^1}^{1-\delta}\|u(t)-M_{\infty} p_t\left(\cdot, x_0\right)\|_{L^m}^\delta \\
			& \leqslant C t^{-\frac{\delta \beta}{2}\left(1-\frac{1}{m}\right)}\|u(t)-M_{\infty} p_t\left(\cdot, x_0\right)\|_{L^1}^{1-\delta} \\
			& =C t^{-\frac{\beta}{2}\left(1-\frac{1}{q}\right)}\|u(t)-M_{\infty} p_t\left(\cdot, x_0\right)\|_{L^1}^{1-\delta} .
		\end{aligned}
		$$
		This implies 
		$$
		\begin{aligned}
			t^{\frac{\beta  }{2}\left(1-\frac{1}{q}\right)}\|u(t)-M_{\infty} p_t\left(\cdot, x_0\right)\|_{L^q}  \leq \|u(t)-M_{\infty} p_t\left(\cdot, x_0\right)\|_{L^1}^{1-\delta} \to 0 
		\end{aligned}
		$$
		as $t\to  \infty, $ where  we  used the $L^1$ convergence in the last step.
		
	\end{proof}
	
	We now consider fractional diffusion with $0<\alpha<1$.  Consider the following Cauchy problem
	\begin{align}\label{key}
		\left\{\begin{array}{l}
			\partial_t u(x, t)+\mathcal{L}^\alpha u(x, t)=-|u|^{p-1} u(x, t), \quad(x, t) \in \mathbb{M} \times(0, \infty), \\
			u(x, 0)=u_0(x) \in L^1(\mathbb{M}) .
		\end{array}\right.
	\end{align}
	Using the  subordination densities  $\displaystyle \int_0^{\infty} \eta_t^\alpha(s) d s=1$ and the  conservativity of $e^{-s \mathcal{L}}$, we have  
	$$
	\int_{\mathbb{M}} K_{\alpha, t}^{\mathcal{L}}(x, y) d \mu(x)=1.
	$$
	For a global nonnegative mild solution with $\lambda=-1$, the mass   satisfies the same  identity:
	$$
	M(t)=\int_{\mathbb{M}} u(x, t) d \mu(x)=M(0)-\int_0^t\|u(s)\|_{L^p}^p d s.
	$$
	In particular, $M(t) \rightarrow M_{\infty} \geqslant 0$ and $\int_0^{\infty}\|u(s)\|_{L^p}^p d s=M(0)-M_{\infty}$.
	
	\begin{theorem}\label{thm:alpha<1}
		Let $0<\alpha<1,0 \leqslant u_0 \in L^1(\mathbb{M}), u_0 \not \equiv 0$, and let $u \in C\left([0, \infty) ; L^1(\mathbb{M})\right)$ be a global nonnegative mild solution of \eqref{key} with  $p>1+\frac {2\alpha}\beta  $. Then:
		\begin{itemize}
			\item[(1)] $\lim _{t \rightarrow \infty} M(t)=M_{\infty}>0$.
			\item[(2)] For every fixed base point $x_0 \in \mathbb{M}$ and every $q \in[1, \infty)$,
			
			$$
			t^{\frac{\beta}{2 \alpha}\left(1-\frac{1}{q}\right)}\left\|u(t)-M_{\infty} K_{\alpha, t}^{\mathcal{L}}\left(\cdot, x_0\right)\right\|_{L^q} \longrightarrow 0 \quad \text { as } t \rightarrow \infty,
			$$
			
			where $K_{\alpha, t}^{\mathcal{L}}$ is the kernel of $e^{-t \mathcal{L}^\alpha}$.
		\end{itemize}
		
	\end{theorem} 
	\begin{proof}
		To prove $M_\infty>0$,   we may assume $0\le u_0\in L^{1}\cap L^{p}$, $u_0\not\equiv0$ and we  can   follow by a similar approach as in the case for $\alpha=1$. Note that  $
		0 \leqslant u(t)\leqslant e^{-t \mathcal{L}^\alpha} u_0.$ 
		This implies that 
		\begin{align}\label{H estimate1}\nonumber
			\|u(t, \cdot)\|_{L^{p}}^{p} & \leq \left\| e^{-t \mathcal{L}^\alpha}u_0\right\|_{L^p}^{p} \\ 
			& \leq \min \left\{ t^{-\frac{\beta    }{2\alpha} \left( p-1\right)}\|u_0\|_{L^1}^{p}, \|u_0\|_{L^p}^p \right\} 
			=H(t, p, \alpha, f).
		\end{align}
		For fixed $\varepsilon \in(0,1]$,  let  $u^{\varepsilon}=u^{\varepsilon}(x, t)$ be the solution of  the following Cauchy problem
		\begin{align*}
			\begin{cases}\partial_t u(x, t)+\mathcal{L}^\alpha u(x, t)=\lambda |u|^{p-1}u,   \\ u(x, 0)=\varepsilon u_0(x). \end{cases}
		\end{align*}
		Then the comparison principle Theorem \ref{thm:comparison} implies that $0 \leq u^{\varepsilon}(x, t) \leq u(x, t)$ for every $x \in \mathbb{M}$ and $t>0$. Thus to show $M_{\infty}>0$, it suffices to show that for small $\varepsilon>0$, we have
		$$
		M_{\infty}^{\varepsilon} \equiv \lim _{t \rightarrow \infty} \int_{\mathbb{M}} u^{\varepsilon}(x, t)  d \mu(x)>0.
		$$
		Note that 
		\begin{align*}
			M_{\infty}^{\varepsilon}=\varepsilon\left\{\int_{\M} u_0(x)  d \mu(x)-\frac{1}{\varepsilon} \int_{0}^{\infty} \int_{\M}\left|u^{\varepsilon}\right|^{p-1} u^{\varepsilon}   d t\; d \mu(x)\right\}.
		\end{align*}
		From \eqref{H estimate1} we can see that \(H(t, p, \alpha, \varepsilon u_0)=\varepsilon^{p} H(t, p, \alpha, u_0)\) and hence
		
		\begin{align*}
			\frac{1}{\varepsilon} \int_{0}^{\infty} \int_{\M} \left|u^{\varepsilon}\right|^{p-1} u^{\varepsilon}    d \mu(x) dt
			& \leq \varepsilon^{p-1} \int_{0}^{\infty}  H(t, p, \alpha,  u_0) d t \\
			& =\varepsilon^{p-1} \left [   \int_{0}^{1}  H(t, p, \alpha,  u_0) d t + \int_{1}^\infty  H(t, p, \alpha,   u_0) d t \right]\\
			& \leq\varepsilon^{p-1} \left[   \int_{0}^{1}  \|u_0\|_{L^p}^p dt + \int_{1}^\infty   t^{-\frac{\beta    }{2\alpha} \left( p-1\right)}\|u_0\|_{L^1}^{p} d t \right]\\
			& \leq \varepsilon^{p-1} \to 0 ~  \text{as}  ~ \varepsilon \to 0,
		\end{align*}
		where in the second last step, the  second integral converges as  $ p>1+\frac{2 \alpha}{\beta    }.$ Thus similar to earlier case 
		\begin{align*}
			M_{\infty}^{\varepsilon}\geq \frac{\varepsilon}{2} \int_{\M} u_0(x)  d \mu(x)>0
		\end{align*}
		for sufficiently small $\varepsilon > 0$ and this completes the proof of the first part.  Next we prove  the asymptotic relation  but   for  the case \(q=1\) first.  
		For fix $t_0>0$ and for $t>t_0$,  as earlier,  we decompose the $L^1$ error as
		$$
		\begin{aligned}
			\| u(t)  -M_{\infty} K_{\alpha, t}^{\mathcal{L}}\left(\cdot, x_0\right) \|_{L^1} &
			\leqslant  \left\|u(t)-e^{-\left(t-t_0\right) \mathcal{L}^\alpha} u\left(t_0\right)\right\|_{L^1} \\
			& +\left\|e^{-\left(t-t_0\right) \mathcal{L}^\alpha} u\left(t_0\right)-M\left(t_0\right) K_{\alpha, t-t_0}^{\mathcal{L}}\left(\cdot, x_0\right)\right\|_{L^1} \\
			& +M\left(t_0\right)\left\|K_{\alpha, t-t_0}^{\mathcal{L}}\left(\cdot, x_0\right)-K_{\alpha, t}^{\mathcal{L}}\left(\cdot, x_0\right)\right\|_{L^1} \\
			& +\left|M\left(t_0\right)-M_{\infty}\right|\left\|K_{\alpha, t}^{\mathcal{L}}\left(\cdot, x_0\right)\right\|_{L^1} .
		\end{aligned}
		$$
		\underline{First term:} The mild formula restarted at $t_0$ and the $L^1$ contraction property implies that
		$$
		\left\|u(t)-e^{-\left(t-t_0\right) \mathcal{L}^\alpha} u\left(t_0\right)\right\|_{L^1} \leqslant \int_{t_0}^t\|u(s)\|_{L^p}^p d s
		$$
		\underline{Second term:}  Let $f \in L^1(\mathbb{M})$ and we denote  $m_f=\displaystyle \int_{\mathbb{M}} f d \mu$. Notice that, by \eqref{L^1}, 
		$$ \left\|e^{-s \mathcal{L}} f-m_f p_s\left(\cdot, x_0\right) \right\|_{L^1}\to 0 \quad \text{as}  ~~ s \rightarrow \infty.$$ 	Now, by the subordination formula and the change of variables		$s=t^{\frac{1}{\alpha}}\sigma$, we obtain
		$$
		\begin{aligned}
			& e^{-t \mathcal{L}^\alpha} f-m_f K_{\alpha, t}^{\mathcal{L}}\left(\cdot, x_0\right) =\int_0^{\infty} \eta_1^\alpha(\sigma)\left[e^{-t^{1 / \alpha} \sigma \mathcal{L}} f-m_f p_{t^{1 / \alpha} \sigma}\left(\cdot, x_0\right)\right] d \sigma.
		\end{aligned}
		$$
		Consequently, Minkowski's inequality and the dominated convergence imply that
		$$
		\left\|e^{-t \mathcal{L}^\alpha} f-m_f K_{\alpha, t}^{\mathcal{L}}\left(\cdot, x_0\right)\right\|_{L^1} \leqslant \int_0^{\infty} \eta_1^\alpha(\sigma) \varphi_f\left(t^{1 / \alpha} \sigma\right) d \sigma \rightarrow 0,
		$$
		where the dominating function is $\left(\|f\|_{L^1}+\left|m_f\right|\right) \eta_1^\alpha(\sigma)$, which is integrable. Now taking $f=u\left(t_0\right)$ and replacing $t$ by $t-t_0$ gives
		$$
		\lim _{t \rightarrow \infty}\left\|e^{-\left(t-t_0\right) \mathcal{L}^\alpha} u\left(t_0\right)-M\left(t_0\right) K_{\alpha, t-t_0}^{\mathcal{L}}\left(\cdot, x_0\right)\right\|_{L^1}=0 .
		$$

		\underline{Third term:}  Using the fact that $\|p_s(\cdot, x_0)\|_{L^1}=1$, we get 
		\begin{align*} 
			& \left\|M (t_{0} ) K_{\alpha, t-t_0}^{\mathcal{L}}(\cdot, x_0)-M (t_{0} ) K_{\alpha, t}^{\mathcal{L}}(\cdot, x_0)\right\| _{L^1} \\\nonumber
			&=  \left\|M (t_{0} )\left[  K_{\alpha, t-t_0}^{\mathcal{L}}(\cdot, x_0)-K_{\alpha, t}^{\mathcal{L}}(\cdot, x_0)\right] \right\| _{L^1} \\\nonumber
			&\leq    |M (t_{0})|    \int_0^{\infty} \left | \eta_{t-t_0}^\alpha(s)-\eta_{t}^\alpha(s)\right | \|p_s(\cdot, x_0)\|_{L^1} d s \\\nonumber
			&\leq    |M (t_{0})|    \int_0^{\infty} \left | \eta_{t-t_0}^\alpha(s)-\eta_{t}^\alpha(s)\right |  d s \\
			&\leq    |M (t_{0})|    \int_0^{\infty} \left |\frac{1}{(t-t_0)^{1 / \alpha}} \eta_1^\alpha\left(\frac{s} { (t-t_0)^{1 / \alpha}}\right)-  \frac{1}{t^{1 / \alpha}} \eta_1^\alpha\left(\frac{s}{ t^{1 / \alpha}}\right)\right |  d s .
		\end{align*}
		With change of variable $s=t^{1 / \alpha} v$, we get 
		\begin{align*}
			& \left\|M (t_{0} ) K_{\alpha, t-t_0}^{\mathcal{L}}(\cdot, x_0)-M (t_{0} ) K_{\alpha, t}^{\mathcal{L}}(\cdot, x_0)\right\| _{L^1} \\\nonumber
			& \leq    |M (t_{0})|    \int_0^{\infty} \left |\frac{t^{1 / \alpha} }{(t-t_0)^{1 / \alpha}} \eta_1^\alpha\left(\frac{t^{1 / \alpha} v} { (t-t_0)^{1 / \alpha}}\right)-   \eta_1^\alpha (v)\right |  d v \\
			& =    |M (t_{0})|    \int_0^{\infty} \left| \tau^{-1 / \alpha} \eta_1^\alpha \left(\tau^{-1 / \alpha}v\right) -    \eta_1^\alpha (v)\right |  d v ,
		\end{align*}
		where $\tau=\frac{t-t_0}{t}$. For $t\to \infty,$ we have $ \tau\to 1$.     Since $\eta_1^\alpha$ is continuous on $(0,\infty)$,
		for every $v>0$, we have
		\[
		\tau^{-1/\alpha}\eta_1^\alpha
		\left(\tau^{-1/\alpha}v\right)
		\longrightarrow \eta_1^\alpha(v)
		\quad \text{as } \tau\to1.
		\]
		Moreover, using the standard estimate
		$\eta_1^\alpha(v)\lesssim (1+v)^{-1-\alpha}$,
		for $\tau\in[1/2,1]$, we obtain
		\[
		\left|\tau^{-1/\alpha}\eta_1^\alpha
		\left(\tau^{-1/\alpha}v\right)
		-\eta_1^\alpha(v)\right|
		\lesssim (1+v)^{-1-\alpha},
		\]
		where the implicit constant is independent of $\tau$.
		Since $(1+v)^{-1-\alpha}\in L^1(0,\infty)$,
		by the dominated convergence theorem, we obtain
		\begin{align}\label{3rd term} \nonumber
			&\lim_{t\to \infty}  \left\|M (t_{0} ) K_{\alpha, t-t_0}^{\mathcal{L}}(\cdot, x_0)-M (t_{0} ) K_{\alpha, t}^{\mathcal{L}}(\cdot, x_0)\right\| _{L^1} \\
			& =    |M (t_{0})|  \lim_{\tau\to 1}   \int_0^{\infty} \left| \tau^{-1 / \alpha} \eta_1^\alpha \left(\tau^{-1 / \alpha}v\right) -    \eta_1^\alpha (v)\right |  d v =0.
		\end{align}
		
		\underline{Fourth term:}  The conservativity of the subordinated semigroup gives
		$$
		\left|M\left(t_0\right)-M_{\infty}\right|\left\|K_{\alpha, t}^{\mathcal{L}}\left(\cdot, x_0\right)\right\|_{L^1}=\left|M\left(t_0\right)-M_{\infty}\right| .
		$$
		Now combining all four estimates with fix $t_0$, we get 
		$$
		\begin{aligned}
			& \underset{t \rightarrow \infty}{\lim \sup }\left\|u(t)-M_{\infty} K_{\alpha, t}^{\mathcal{L}}\left(\cdot, x_0\right)\right\|_{L^1} \\
			& \quad \leqslant \int_{t_0}^{\infty}\|u(s)\|_{L^p}^p d s+\left|M\left(t_0\right)-M_{\infty}\right|=2\left(M\left(t_0\right)-M_{\infty}\right).
		\end{aligned}
		$$
		Finally letting $t_0 \rightarrow \infty$ to obtain the $L^1$ convergence. Now for $1<q<m<\infty$, setting $\delta=\frac{(1-\frac 1 q)}{(1-\frac1 m)} \in(0,1)$, using H\"older's inequality, we have  
		$$
		\begin{aligned}
			\left\|u(t)-M_{\infty} K_{\alpha, t}^{\mathcal{L}}\left(\cdot, x_0\right)\right\|_{L^q} & \leqslant\left\|u(t)-M_{\infty} K_{\alpha, t}^{\mathcal{L}}\left(\cdot, x_0\right)\right\|_{L^1}^{1-\delta}\left\|u(t)-M_{\infty} K_{\alpha, t}^{\mathcal{L}}\left(\cdot, x_0\right)\right\|_{L^m}^\delta \\
			& \leqslant C t^{-\frac{\delta \beta }{2 \alpha}\left(1-\frac{1}{m}\right)}\left\|u(t)-M_{\infty} K_{\alpha, t}^{\mathcal{L}}\left(\cdot, x_0\right)\right\|_{L^1}^{1-\delta} \\
			& =C t^{-\frac{\beta}{2 \alpha}\left(1-\frac{1}{q}\right)}\left\|u(t)-M_{\infty} K_{\alpha, t}^{\mathcal{L}}\left(\cdot, x_0\right)\right\|_{L^1}^{1-\delta} .
		\end{aligned}
		$$
		Multiplying both sides by  $t^{\frac{\beta}{2 \alpha}\left(1-\frac{1}{q}\right)}$ and using the $L^1$ convergence we have the desire result   for every $q \in[1, \infty)$.
		
	\end{proof}
	
	\begin{remark}[Endpoint  convergence]
		The asymptotic convergence established in Theorems \eqref{thm:alpha=1}
		and \eqref{thm:alpha<1} also holds for $q=\infty$. Indeed, for
		$0<\alpha\leq1$, we know that   $K_{1,t}^{\mathcal L}(\cdot,x_0)=p_t(\cdot,x_0)$.
		Restarting the mild formulation at $t/2$ and using
		the kernel semigroup property, we obtain
		\[
		\begin{aligned}
			u(t)-M_\infty K_{\alpha,t}^{\mathcal L}(\cdot,x_0)
			=S_\alpha(t/2)
			\left(u(t/2)-M_\infty K_{\alpha,\frac{t}{2}}^{\mathcal L}(\cdot,x_0)\right)-\int_{t/2}^t S_\alpha(t-s)u(s)^p\,ds.
		\end{aligned}
		\]
		By the $L^1$-$L^\infty$ smoothing estimate,
		the $L^\infty$-contractivity of the semigroup,
		and the estimate $\|u(s)\|_{L^\infty}\lesssim s^{-{\frac{\beta}{2\alpha}}}$,
		we have
		\[
		\begin{aligned}
			t^{\frac{\beta}{2\alpha}}\|u(t)-M_\infty K_{\alpha,t}^{\mathcal L}(\cdot,x_0)\|_{L^\infty}
			&\lesssim
			\|u(t/2)-M_\infty K_{\alpha,\frac{t}{2}}^{\mathcal L}(\cdot,x_0)    \|_{L^1}
			+t^{\frac{\beta}{2\alpha}}\int_{t/2}^t s^{-{\frac{\beta}{2\alpha}} p}\,ds\\
			&\lesssim
			\|u(t/2)-M_\infty K_{\alpha,\frac{t}{2}}^{\mathcal L}(\cdot,x_0)\|_{L^1}
			+t^{1-{\frac{\beta}{2\alpha}}(p-1)}.
		\end{aligned}
		\]
		Since $p>1+\frac{2\alpha}{\beta}$, we have
		${\frac{\beta}{2\alpha}}(p-1)>1$. Therefore, by the already established
		$L^1$ asymptotic convergence, we conclude that
		\[
		\lim_{t\to\infty}
		t^{\frac{\beta}{2\alpha}}
		\left\|u(t)-M_\infty
		K_{\alpha,t}^{\mathcal L}(\cdot,x_0)
		\right\|_{L^\infty}=0.
		\]
		Hence, the asymptotic convergence holds for every
		$1\leq q\leq\infty$.
	\end{remark}
	\section{Large time behaviour in the subcritical and critical case}\label{sec6}
	This section is devoted to study large time behaviour of the solution to the \eqref{key} with $\lambda=-1$  for the subcritical and  critical range.     We prove the following  result regarding decay of mass in the subcritical and critical range.
	\begin{theorem}\label{thm:mass-decay}
		Let $0<\alpha\leq1$, $1<p\leq1+\frac{2\alpha}{\beta}$,
		$0\leq u_0\in L^1(\mathbb M)$, and let
		$u\in C([0,\infty);L^1(\mathbb M))$
		be a global nonnegative mild solution of \eqref{key} 
		with $\lambda=-1$. Then
		\[
		\lim_{t\to\infty}M(t)=0.
		\]
	\end{theorem}
	\begin{proof}
		Since the semigroup $S_\alpha(t)=e^{-t\mathcal L^\alpha}$
		is positivity preserving, the mild formulation and
		the nonnegativity of $u$ imply that
		\begin{equation}\label{mass:comparison}
			0\leq u(t,x)\leq S_\alpha(t)u_0(x),
			\qquad t>0,\quad \text{a.e. }x\in\mathbb M.
		\end{equation}
		Moreover, integrating the mild formulation over
		$\mathbb M$ and using the nonnegativity, symmetry
		and conservativity of the fractional heat kernel,
		together with Tonelli's theorem, we obtain
		\begin{equation}\label{mass:identity}
			M(t)+\int_0^t\int_{\mathbb M}
			u(s,x)^p\,d\mu(x)\,ds=M(0).
		\end{equation}
		This shows that $M(t)$ is nonnegative and
		nonincreasing. Therefore, a finite limit exists,
		say $M(t)\downarrow M_\infty\geq0$, and
		\begin{equation}\label{mass:finite}
			\int_0^\infty\|u(t)\|_{L^p}^p\,dt
			=M(0)-M_\infty<\infty.
		\end{equation}
		Suppose, by contradiction, that $M_\infty>0$.  	For $t>0$ and $R\geq1$, set
		$r:=Rt^{\frac{1}{2\alpha}}$. We first establish the following tail estimate
		for the fractional heat kernel:
		\begin{equation}\label{mass:tail}
			\int_{\{x:d(x,y)\geq r\}}
			K_{\alpha,t}^{\mathcal L}(x,y)\,d\mu(x)
			\lesssim R^{-2\alpha},
		\end{equation}
		uniformly in $t>0$, $y\in\mathbb M$ and $R\geq1$,
		where the implicit constant may depend on
		$\alpha$, $\beta$ and the constants in the
		Gaussian and volume growth estimates. For $0<\alpha<1$, from \eqref{pre:kernel-upper}, we have the 
		the following polynomial upper bound for the fractional heat kernel 
		\begin{align*}
			K_{\alpha,t}^{\mathcal L}(x,y)\lesssim\frac{t}{d(x,y)^{\beta+2\alpha}}.
		\end{align*}
		For $\alpha=1$, using the Gaussian upper bound
		and the elementary inequality
		$e^{-cs}\lesssim s^{-N}$ for $s>0$ and $N>0$,
		with $N=(\beta+2)/2$, we obtain
		\begin{align*}
			K_{1,t}^{\mathcal L}(x,y)
			&=p_t(x,y)\\
			&\lesssim t^{-\frac{\beta}{2}}
			\exp\left(-c\frac{d(x,y)^2}{t}\right)\\
			&\lesssim\frac{t}{d(x,y)^{\beta+2}},
			\qquad x\neq y.
		\end{align*}
		Consequently, for every $0<\alpha\leq1$, we get  
		\begin{equation}\label{mass:kernel-bound}
			K_{\alpha,t}^{\mathcal L}(x,y)
			\lesssim\frac{t}{d(x,y)^{\beta+2\alpha}},
			\qquad x\neq y.
		\end{equation}
		We define
		\[
		A_j:=\{x\in\mathbb M:
		2^jr\leq d(x,y)<2^{j+1}r\},
		\qquad j\geq0.
		\]
		Using the kernel estimate \eqref{mass:kernel-bound}, a dyadic decomposition,
		and the upper volume growth bound, we obtain
		\begin{align*}
			\int_{\{d(x,y)\geq r\}}
			K_{\alpha,t}^{\mathcal L}(x,y)\,d\mu(x)
			&=\sum_{j=0}^\infty
			\int_{A_j}K_{\alpha,t}^{\mathcal L}(x,y)\,d\mu(x)\\
			&\lesssim t\sum_{j=0}^\infty
			\frac{\mu(A_j)}{(2^jr)^{\beta+2\alpha}}\\
			&\lesssim t\sum_{j=0}^\infty
			\frac{\mu(B(y,2^{j+1}r))}
			{(2^jr)^{\beta+2\alpha}}\\
			&\lesssim t\sum_{j=0}^\infty
			\frac{(2^{j+1}r)^\beta}
			{(2^jr)^{\beta+2\alpha}}\\
			&\lesssim r^{-2\alpha}t 
			\sum_{j=0}^\infty2^{-2\alpha j}\lesssim R^{-2\alpha},
		\end{align*}
		where we have used $r^{-2\alpha}t=R^{-2\alpha}$
		and the convergence of the geometric series
		$\sum_{j=0}^\infty2^{-2\alpha j}$ for $\alpha>0$ and 
		this proves \eqref{mass:tail}. Now, for a fix $x_0\in\mathbb M$, by
		\eqref{mass:comparison} and Tonelli's theorem,
		we obtain
		\begin{align*}
			\int_{\mathbb M\setminus B(x_0,2r)}
			u(t,x)\,d\mu(x)
			&\leq\int_{\mathbb M}u_0(y)
			\left(
			\int_{\mathbb M\setminus B(x_0,2r)}
			K_{\alpha,t}^{\mathcal L}(x,y)\,d\mu(x)
			\right)d\mu(y)\\
			&=I_1(t)+I_2(t),
		\end{align*}
		where
		\begin{align*}
			I_1(t)
			&:=\int_{B(x_0,r)}u_0(y)
			\left(
			\int_{\mathbb M\setminus B(x_0,2r)}
			K_{\alpha,t}^{\mathcal L}(x,y)\,d\mu(x)
			\right)d\mu(y),\\
			I_2(t)
			&:=\int_{\mathbb M\setminus B(x_0,r)}u_0(y)
			\left(
			\int_{\mathbb M\setminus B(x_0,2r)}
			K_{\alpha,t}^{\mathcal L}(x,y)\,d\mu(x)
			\right)d\mu(y).
		\end{align*}
		For $y\in B(x_0,r)$ and
		$x\notin B(x_0,2r)$, the triangle inequality
		gives
		\[
		d(x,y)\geq d(x,x_0)-d(y,x_0)\geq r.
		\]
		Hence, by \eqref{mass:tail} and the nonnegativity
		of $u_0$ and $K_{\alpha,t}^{\mathcal L}$, we have
		\begin{align*}
			I_1(t)
			&\leq \int_{B(x_0,r)}u_0(y)
			\left(
			\int_{\{d(x,y)\geq r\}}
			K_{\alpha,t}^{\mathcal L}(x,y)\,d\mu(x)
			\right)d\mu(y)\\
			&\lesssim R^{-2\alpha}
			\int_{B(x_0,r)}u_0(y)\,d\mu(y)\\
			&\leq R^{-2\alpha}\|u_0\|_{L^1}.
		\end{align*}
		On the other hand, by the nonnegativity, symmetry
		and conservativity of the fractional heat kernel,
		we obtain
		\begin{align*}
			I_2(t)
			&\leq
			\int_{\mathbb M\setminus B(x_0,r)}
			u_0(y)
			\left(
			\int_{\mathbb M}
			K_{\alpha,t}^{\mathcal L}(x,y)\,d\mu(x)
			\right)d\mu(y)\\
			&=\int_{\mathbb M\setminus B(x_0,r)}
			u_0(y)\,d\mu(y).
		\end{align*}
		Combining the above estimates, we obtain
		\begin{align}\label{mass:exterior}
			\int_{\mathbb M\setminus B(x_0,2r)}
			u(t,x)\,d\mu(x)
			&\leq
			C_\alpha R^{-2\alpha}\|u_0\|_{L^1}
			+\int_{\mathbb M\setminus B(x_0,r)}
			u_0(y)\,d\mu(y).
		\end{align}
		Choose $R\geq1$ sufficiently large such that
		\[
		C_\alpha R^{-2\alpha}\|u_0\|_{L^1}
		\leq\frac{M_\infty}{4}.
		\]
		Since $u_0\in L^1(\mathbb M)$ and, for fixed $R>0$,
		$r=Rt^{\frac{1}{2\alpha}}\to\infty$ as $t\to\infty$,
		the dominated convergence theorem yields
		\[
		\lim_{t\to\infty}
		\int_{\mathbb M\setminus B(x_0,r)}
		u_0(y)\,d\mu(y)=0.
		\]
		Therefore, since $M_\infty>0$, there exists
		$T>0$ such that
		\[
		\int_{\mathbb M\setminus B(x_0,r)}
		u_0(y)\,d\mu(y)
		\leq\frac{M_\infty}{4},
		\qquad t\geq T.
		\]
		Thus, by \eqref{mass:exterior}, we obtain
		\[
		\int_{\mathbb M\setminus B(x_0,2r)}
		u(t,x)\,d\mu(x)
		\leq\frac{M_\infty}{2},
		\qquad t\geq T.
		\]
		Since $M(t)\geq M_\infty$, it follows that
		\begin{align}\label{mass:interior}\nonumber
			\int_{B(x_0,2r)}u(t,x)\,d\mu(x)
			&=M(t)-\int_{\mathbb M\setminus B(x_0,2r)}
			u(t,x)\,d\mu(x)\\
			&\geq M_\infty-\frac{M_\infty}{2}=\frac{M_\infty}{2},
			\qquad t\geq T.
		\end{align}
		Since \eqref{mass:finite} implies that
		$u(t)\in L^p(\mathbb M)$ for a.e. $t>0$,
		by H\"older's inequality and the upper volume
		growth bound, we obtain, for a.e. $t\geq T$, we get
		\begin{align*}
			\frac{M_\infty}{2}
			&\leq\int_{B(x_0,2r)}u(t,x)\,d\mu(x)\\
			&\leq\|u(t)\|_{L^p}
			\mu(B(x_0,2r))^{1-\frac1p}\\
			&\lesssim\|u(t)\|_{L^p}
			R^{\beta(1-\frac1p)}
			t^{\frac{\beta}{2\alpha}(1-\frac1p)}.
		\end{align*}
		Consequently, for a.e. $t\geq T$, we obtain
		\begin{equation}\label{mass:nonlinear-lower}
			\|u(t)\|_{L^p}^p
			\gtrsim M_\infty^pR^{-\beta(p-1)}
			t^{-\frac{\beta(p-1)}{2\alpha}}.
		\end{equation}
		Since $1<p\leq1+\frac{2\alpha}{\beta}$, we have
		$0<\frac{\beta(p-1)}{2\alpha}\leq1$.
		Consequently,
		\begin{align*}
			\int_0^\infty\|u(t)\|_{L^p}^p\,dt
			&\geq\int_T^\infty\|u(t)\|_{L^p}^p\,dt\\
			&\gtrsim M_\infty^pR^{-\beta(p-1)}
			\int_T^\infty
			t^{-\frac{\beta(p-1)}{2\alpha}}\,dt\\
			&=\infty,
		\end{align*}
		which contradicts \eqref{mass:finite}.
		Hence, $M_\infty=0$, and this completes the proof.
	\end{proof}
	
	\begin{remark}
		We emphasize that the proof of
		Theorem \ref{thm:mass-decay} does not require
		the time-derivative estimate {\rm (A2)} or the
		local spatial regularity assumption {\rm (A3)}.
		The polynomial volume growth, the Gaussian
		upper bound {\rm (A1)}, and the positivity
		and conservativity of the heat semigroup
		are sufficient to establish the decay of
		the total mass in the subcritical and
		critical cases.
	\end{remark}

	\section{Examples}\label{sec7}
	In this section, we   see some  particular examples of our metric measure frame.  In each of the examples, the 
	underlying measure satisfies  the volume bounds $
	c r^\beta\leq\mu(B(x,r))\leq C r^\beta.
	$
	The operator $\mathcal L$ is the
	nonnegative self-adjoint operator associated with the corresponding
	Dirichlet form.  
	
	\begin{example}[Euclidean space and the Laplacian]\label{examples:euclidean}
		Let $\mathbb{M}=\mathbb{R}^n$, 
		$n\geq1$, 
		with the Lebesgue measure,
		and let $\mathcal L=-\Delta$. Then $\mu(B(x,r))=\omega_n r^n$ and 
		\[
		p_t(x,y)=\frac{1}{(4\pi t)^{n/2}}
		\exp\left(-\frac{|x-y|^2}{4t}\right),
		\]
		where $\omega_n$ is the volume of the Euclidean unit ball. In this case $\beta=n$  and  
		$$\int_{\mathbb{R}^n}p_t(x,y)\,dy=1.$$ Moreover, 
		\begin{align*}
			|\partial_t p_t(x,y)|
			&\leq Ct^{-1-n/2}\exp\left(-c\frac{|x-y|^2}{t}\right),\\
			|\nabla_xp_t(x,y)|
			&\leq Ct^{-(n+1)/2}\exp\left(-c\frac{|x-y|^2}{t}\right).
		\end{align*}
		The mean value theorem along the segment from $x$ to $x'$ gives, when
		$|x-x'|\leq\sqrt t$,
		\[
		|p_t(x,y)-p_t(x',y)|
		\leq Ct^{-n/2}\frac{|x-x'|}{\sqrt t}
		\exp\left(-c\frac{|x-y|^2}{t}\right).
		\]
		Thus  it satisfies (A1)-(A3) with regularity exponent $\varepsilon=1$. In this case the    critical exponent is $p_c=1+\frac{2\alpha}{n}.$
	\end{example}
	
	\begin{example}[The Neumann Laplacian on a half-space]\label{examples:neumann}
		Let $\M=\overline{\mathbb{R}^n_+}$, where
		$\mathbb{R}^n_+=\{x\in\mathbb{R}^n:x_n>0\}$, with the restricted Euclidean distance and  let $\mathcal L=-\Delta_N$ be the nonnegative Neumann Laplacian, associated
		with the form
		\[
		\mathcal E_N(f,f)=\int_{\mathbb{R}^n_+}|\nabla f|^2\,dx,
		\qquad D(\mathcal E_N)=H^1(\mathbb{R}^n_+).
		\] Then 
		For every $x\in\M$ and $r>0$,
		$$
		|B(x,r)\cap\mathbb{R}^n_+| \approx \frac{\omega_n}{2}r^n, \quad \int_{\mathbb{R}^n_+}p_t^N(x,y)\,dy =1,
		$$
		where $p_t^N(x,y)=G_t(x-y)+G_t(x-y^*)$ and $ 
		G_t(z)=(4\pi t)^{-n/2}e^{-|z|^2/(4t)}, y^*=(y_1,\ldots,y_{n-1},-y_n).
		$ 
It satisfies (A1)-(A3) with regularity exponent $\varepsilon=1$, see \cite{GS2011}.  In this case, the corresponding equation
		and threshold are
		\[
		\partial_tu+(-\Delta_N)^\alpha u=-u^p,
		\qquad p_c=1+\frac{2\alpha}{n}.
		\]
		
	\end{example}
	
	\begin{example}[Sub-Laplacian on the Heisenberg group]
		\label{examples:heisenberg}
		Let $\M=\mathbb H^m$ with group law
		\[
		(x,y,\tau)\cdot(x',y',\tau')
		=\left(x+x',y+y',\tau+\tau'
		+\frac12(x\cdot y'-y\cdot x')\right),
		\]
		with Haar measure $d\mu=dx\,dy\,d\tau$ and the
		Carnot--Carath\'eodory distance associated with the orthonormal
		horizontal vector fields
		\[
		X_j=\partial_{x_j}-\frac{y_j}{2}\partial_\tau,
		\qquad
		Y_j=\partial_{y_j}+\frac{x_j}{2}\partial_\tau,
		\qquad j=1,\ldots,m.
		\]
		Consider the positive sub-Laplacian
		\[
		\mathcal L=-\Delta_{\mathbb H}
		:=-\sum_{j=1}^m(X_j^2+Y_j^2).
		\]
		Then the left invariance consequently gives
		\[
		\mu(B(g,r))=\mu(B(e,1))r^Q,
		\qquad \beta=Q=2m+2
		\]
		Also, the subelliptic heat kernel is conservative and satisfies two-sided Gaussian bounds and Gaussian bounds for its time and horizontal derivatives; see \cite{JSC,CCM}. Thus  it satisfies (A1)-(A3) with regularity exponent $\varepsilon=1$. The corresponding equation
		and threshold are
		\[
		\partial_tu+(-\Delta_{\mathbb H})^\alpha u=-u^p,
		\qquad p_c=1+\frac{2\alpha}{Q}
		=1+\frac{\alpha}{m+1}.
		\]
		
	\end{example}
	
	\begin{example}[A nonflat complete Riemannian surface]
		\label{examples:surface}
		On $\mathbb{R}^2$, using the polar coordinates $(r,\theta)$,   define the metric
		\[
		g=dr^2+f(r)^2d\theta^2,
		\qquad f(r)=\frac{r+\tanh r}{2},\qquad 0\leq\theta<2\pi.
		\]
		The origin is included by smooth extension: $f(0)=0$, $f'(0)=1$,
		and $f(r)=r-r^3/6+O(r^5)$ is odd and smooth. With $g_E$ denoting the
		Euclidean metric, the inequalities $r/2\leq f(r)\leq r$ give
		\[
		\frac14g_E\leq g\leq g_E,
		\qquad \frac12d_E\leq d_g\leq d_E.
		\]
		Thus the surface is complete and its volume measure satisfies
		\[
		d\mu_g=f(r)\,dr\,d\theta=\frac{f(r)}r\,dx,
		\qquad \frac12\,dx\leq d\mu_g\leq dx.
		\]
		For every center $x$ and radius $R>0$, $ 
		B_E(x,R)\subseteq B_g(x,R)\subseteq B_E(x,2R)$ and hence $$
		\frac{\pi}{2}R^2
		\leq\mu_g(B_g(x,R))\leq4\pi R^2.
		$$
		Thus the global density condition holds with $\beta=2$, uniformly in the center. Moreover,
		\[
		f''(r)=-\operatorname{sech}^2r\,\tanh r,
		\qquad
		K_g(r)=-\frac{f''(r)}{f(r)}
		=\frac{\operatorname{sech}^2r\,\tanh r}{f(r)}>0
		\quad(r>0).
		\]
		Let $\mathcal L=-\Delta_g$, where for $r>0$ and
		\[
		\Delta_g=\partial_r^2+\frac{f'(r)}{f(r)}\partial_r
		+\frac1{f(r)^2}\partial_\theta^2.
		\]
		Note that the heat semigroup is conservative. Moreover, on complete manifolds with nonnegative Ricci curvature, the heat kernel satisfies Gaussian bounds and the required estimates for its time derivative and spatial gradient; see
		\cite{GPZ}. Thus (A1)-(A3) hold, with (A3) holds but  with
		local range. Consequently the results apply to
		\[
		\partial_tu+(-\Delta_g)^\alpha u=-u^p,
		\qquad p_c=1+\frac{2\alpha}{2}=1+\alpha.
		\]
	\end{example}
	
	More generally, the same conclusions hold on every complete connected
	$n$-dimensional Riemannian manifold with nonnegative Ricci curvature and
	positive asymptotic volume ratio
	\[
	a=\lim_{R\to\infty}
	\frac{\mu_g(B_g(0,R))}{\omega_nR^n}>0.
	\]
	Indeed, for $\ell=d_g(o,x)$ and $R>\ell$, $
	B_g(o,R-\ell)\subseteq B_g(x,R)\subseteq B_g(o,R+\ell).
	$
	Moreover, for every $x$ and $r>0$, we have
	\[
	a\omega_n r^n\leq\mu_g(B_g(x,r))\leq\omega_n r^n.
	\]
	This shows that  $\beta=n$.

	\begin{example}[Symmetric divergence-form operators with bounded weights]
		\label{examples:elliptic}
		Let $\M=\mathbb{R}^n$ with Euclidean distance and $d\mu(x)=w(x)\,dx$, where
		\[
		0<m_0\leq w(x)\leq m_1<\infty\qquad\text{for almost every }x.
		\]
		For $0<\lambda\leq\Lambda<\infty$, let $A(x)$ be a real measurable symmetric matrix satisfying
		\[
		\lambda w(x)|\xi|^2\leq\xi^{\mathsf T}A(x)\xi
		\leq\Lambda w(x)|\xi|^2,
		\qquad\xi\in\mathbb{R}^n.
		\]
		On $L^2(\M,\mu),$ we consider the closed Dirichlet form
		\[
		\mathcal E(f,h)=\int_{\mathbb{R}^n}A\nabla f\cdot\nabla h\,dx,
		\qquad D(\mathcal E)=H^1(\mathbb{R}^n),
		\]
		with $\mathcal L=-w^{-1}\operatorname{div}(A\nabla).$ Moreover,
		\begin{equation}\label{examples:weighted-volume}
			m_0\omega_n r^n\leq\mu(B(x,r))\leq m_1\omega_n r^n,
			\qquad \beta=n.
		\end{equation}
		The Gaussian estimate for the
		time derivative follows from the analytic semigroup estimate; see
		\cite{SturmI,SturmII,SturmIII}.  The corresponding equation
		and threshold are
		\[
		\partial_tu+
		\bigl[-w^{-1}\operatorname{div}(A\nabla)\bigr]^\alpha u=-u^p,
		\qquad p_c=1+\frac{2\alpha}{n}.
		\]
		
	\end{example}
	
	\begin{example}[The Engel group]
		\label{examples:engel}
		On $\mathbb{R}^4$ with coordinates $(x,y,z,w)$ consider the vector fields
		\[
		X_1=\partial_x,\qquad
		X_2=\partial_y+x\partial_z+\frac{x^2}{2}\partial_w.
		\]
		These are the left-invariant fields of the Engel group.  Equip it with
		Lebesgue  measure, the Carnot--Carath\'eodory distance generated
		by $X_1,X_2$, and
		\[
		\mathcal L=-(X_1^2+X_2^2).
		\]
		The homogeneous dilations are
		$
		\delta_r(x,y,z,w)=(rx,ry,r^2z,r^3w),
		$
		and consequently
		\begin{align*}
			d(\delta_r g,\delta_r h)=r\,d(g,h), &\quad \det D\delta_r=r^{1+1+2+3}=r^7\\
			\mu(B(g,r))&=\mu(B(e,1))r^7.
		\end{align*}
		Thus $\beta=Q=7$, although the topological dimension is $4$. The
		sub-Laplacian heat kernel has the Gaussian bounds for
		itself, its time derivative and its horizontal gradient; see \cite{CCM}. Therefore the equation and its mass threshold are
		\[
		\partial_tu+\bigl[-(X_1^2+X_2^2)\bigr]^\alpha u=-u^p,
		\qquad p_c=1+\frac{2\alpha}{7}.
		\]
		
Our framework also  applies to any Carnot
		group $\mathbb G$ of homogeneous dimension $Q$,
		equipped with its Carnot--Carath\'eodory distance,
		Haar measure, and the canonical sub-Laplacian
		$ 
		L=-\sum_{j=1}^{m}X_j^2,
		$
		where $\{X_j\}_{j=1}^{m}$ is a basis of the first
		stratum of its Lie algebra. The corresponding
		volume-growth exponent is $\beta=Q$, and hence
		the critical exponent is
		$ 
		p_c=1+\frac{2\alpha}{Q}.
		$
	\end{example}

	\begin{example}[An unbounded fractal with Gaussian diffusion]
		Fix $Q>1$ and set $V(r)=r^Q$ and $\Psi(r)=r^2$.
		The existence criterion in
		\cite[Theorem 2.7]{Murugan} is satisfied since,
		for $0<r\leq R$,
		\[
		\frac{\Psi(R)}{\Psi(r)}
		=\left(\frac{R}{r}\right)^2
		\leq\left(\frac{R}{r}\right)^{Q+1}
		=\frac{RV(R)}{rV(r)}.
		\]
		Consequently, there exists an unbounded Laakso-type
		metric measure space $(\mathbb M_Q,d_Q,\mu_Q)$
		equipped with a strongly local regular symmetric
		Dirichlet form whose nonnegative self-adjoint
		generator is denoted by $\mathcal L_Q$.
		Moreover,
		\[
		cr^Q\leq\mu_Q(B(x,r))\leq Cr^Q,
		\]
		and the associated heat kernel satisfies
		\[
		ct^{-Q/2}\exp\left(-C\frac{d_Q(x,y)^2}{t}\right)
		\leq p_t(x,y)
		\leq Ct^{-Q/2}
		\exp\left(-c\frac{d_Q(x,y)^2}{t}\right).
		\]
		 From  \cite{Davies} and  \cite{BGK}, one can see that the heat kernel satisfies (A1)--(A3)
	 with $\beta=Q$. For the corresponding
		conservative semigroup, our results apply
		to the equation
		\[
		\partial_t u+\mathcal L_Q^\alpha u=-u^p,
		\qquad
		p_c=1+\frac{2\alpha}{Q}.
		\]
	\end{example}

	\begin{corollary}[Mass behavior for the above examples]
		Let $(\M,d,\mu,\mathcal L)$ be any of the preceding examples and let $\beta$ be its volume-growth exponent. For nonnegative
		$u_0\in L^1(\M,\mu)$, let $u$ be the global nonnegative mild solution
		of
		\[
		\partial_tu+\mathcal L^\alpha u=-u^p,\qquad u(0)=u_0,
		\qquad M(t)=\int_{\M}u(t,x)\,d\mu(x).
		\]
		The mass-decay and large-time asymptotic results yield:
		\begin{enumerate}
			\item If $0<\alpha\leq 1$ and $1<p\leq1+\frac{2\alpha}{\beta}$, then
			\[
			\lim_{t\to\infty}M(t)=0.
			\]
			\item If $0<\alpha\leq1$, $p>1+\frac{2\alpha}{\beta}$ and $u_0\not\equiv0$,
			then $M(t)\to M_\infty>0$. For every fixed $x_0\in\M$ and
			$1\leq q<\infty$,
			\[
			t^{\frac{\beta}{2\alpha}(1-\frac1q)}
			\|u(t)-M_\infty K_{\alpha,t}(\cdot,x_0)\|_{L^q(\M,\mu)}
			\longrightarrow0.
			\]
			Here $K_{\alpha,t}$ is the kernel of $e^{-t\mathcal L^\alpha}$;
			when $\alpha=1$, it is the ordinary heat kernel $p_t$.
		\end{enumerate}
	\end{corollary}
	
	\begin{example}[Dunkl Laplacian: supercritical case] Let $\mathcal R\subset\mathbb R^n$ be a finite reduced root system and let $G$ be  the  group generated by the reflections. Let $k:\mathcal R\to[0,\infty)$ be a $G$-invariant multiplicity. Let $\mathcal L=-\Delta_k$ be the Dunkl Laplacian with
		nonnegative reflection-invariant multiplicity $k$, and set
		\[
		d\mu_k(x)=c_k\prod_{a\in\mathcal R_+}
		|\langle a,x\rangle|^{2k(a)}\,dx,
		\qquad Q=n+2\sum_{a\in\mathcal R_+}k(a).
		\]
		For $0<\alpha\leq1$, the fractional Dunkl heat semigroup
		is positive and conservative (see \cite{ADH}), and satisfies
		\[
		\|e^{-t(-\Delta_k)^\alpha}f\|_{L^\infty(\mu_k)}
		\leq Ct^{-Q/(2\alpha)}\|f\|_{L^1(\mu_k)}.
		\]
		The absorption equation admits a unique
		global nonnegative mild solution for every $p>1$ and
		$0\leq u_0\in L^1(\mu_k)$.
		Using the known linear asymptotics, the supercritical
		semigroup argument yields, for $u_0\not\equiv0$ and
		$p>1+\frac{2\alpha}Q$, we have $M(t)\to M_\infty>0$ and 
		\[
		t^{\frac{Q}{2\alpha}(1-\frac1q)}
		\|u(t)-M_\infty H_{\alpha,t}^k\|_{L^q(\mu_k)}
		\to0,\quad 1\leq q<\infty,
		\]
		where $M(t)=\int u(t)\,d\mu_k$ and
		$H_{\alpha,t}^k$ is the fractional Dunkl heat-kernel; see
		\cite{Mukherjee}. Note that  
		for $k\not\equiv0$  the Euclidean Gaussian bound (A1) generally fails     \cite{DH}. Hence the critical/subcritical mass-decay
		theorem does not apply directly from our above mentioned frame, and $M(t)\to0$ for
		$1<p\leq1+\frac{2\alpha}Q$ is not asserted here. 
	\end{example}
	
	\section*{Acknowledgments} 
	M.I. is supported by JSPS KAKENHI Grant Numbers
	JP25K24910 and JP23K03174.  SSM is supported by the DST-INSPIRE Faculty Fellowship, Registration no. IFA23-MA203.  IS is supported by the Institute post doctoral fellowship, Indian Institute of Technology Bombay.
	
\end{document}